\documentclass[11pt,reqno]{amsart}
\usepackage{amsthm, amsmath,amsfonts,amssymb,euscript,hyperref,graphics,color}
\usepackage{graphicx}

\usepackage{latexsym}
\usepackage{cite}
\usepackage{verbatim}

\newcommand{\nnb}{\nonumber}

\newcommand{\p}{\partial}

\newcommand{\D}{\mathcal{D}}
\newcommand{\R}{\mathcal{R}}

\newcommand{\di}{\mathrm{d}} 

\newcommand{\Cb}{\underline{C}}
\newcommand{\Cub}{\underline{C}_{\underline{u}}}
\newcommand{\ub}{\underline{u}}
\newcommand{\hb}{\underline{h}}

\newcommand{\ha}{\hat{w}}

\newcommand\alp{\alpha^\prime}
\newcommand\Php{\Phi^\prime}

\newcommand{\M}{\mathcal{M}}
\newcommand{\FW}{\mathfrak{W}}

\newcommand{\tmu}{\tilde{\mu}}
\newcommand{\tal}{\widetilde{\alpha}}
\newcommand{\tO}{\widetilde{\Omega^2 h}}
\newcommand{\tir}{\tilde{r}}
\newcommand{\ftr}{\frac{\tilde{r}}{r} }
\newcommand{\tih}{\tilde{h}}
\newcommand{\thb}{\tilde{\underline{h}}}
\newcommand{\tbe}{\widetilde{\be}}
\newcommand{\tPh}{\widetilde{\Ph}}
\newcommand{\tX}{\widetilde{X}}
\newcommand{\tInt}{\text{Int}}
\newcommand{\tExt}{\text{Ext}}
\newcommand{\Er}{\text{Er}}
\newcommand{\ove}{\overline}

\newcommand\ka{\kappa}
\newcommand\al{\alpha}
\newcommand\be{\beta}

\newcommand\Ga{\Gamma}
\newcommand\de{\delta}

\newcommand\ep{\epsilon}

\newcommand\ld{\lambda}
\newcommand\Ld{\Lambda}
\newcommand\si{\sigma}

\newcommand\ph{\phi}
\newcommand\Ph{\Phi}

\newcommand\Om{\Omega}
\renewcommand\th{\theta}
\newcommand{\vep}{\varepsilon}

\def\<{\left\langle} \def\>{\right\rangle}
\def\({\left(} \def\){\right)}

\newcommand{\bpf}{\begin{proof}}
	\newcommand{\epf}{\end{proof}}

\newcommand{\bg}{\begin}
\newcommand{\ed}{\end}

\newcommand{\beq}{\begin{equation}}
	\newcommand{\eeq}{\end{equation}}

\newcommand{\ali}[2]{
	\begin{align}\label{E:#1}
		#2
	\end{align}
}
\newcommand{\alis}[1]{
	\begin{align*}
		#1
	\end{align*}
}

\newtheorem{theorem}{Theorem}[section]
\newtheorem{lemma}[theorem]{Lemma}
\newtheorem{proposition}[theorem]{Proposition}

\newtheorem{remark}[theorem]{Remark}

\numberwithin{equation}{section}
\newtheorem{assumption}[theorem]{Assumption}

\allowdisplaybreaks[4]

\begin{document}
	\title[Extension principle for SSEYM]{An extension principle for the Einstein Yang--Mills system in weighted $H^1$ space}

	\author[J. Li]{Junbin Li} 
	\email{lijunbin@mail.sysu.edu.cn}
	\address{Department of Mathematics, Sun Yat-sen University, Guangzhou 510275, China}
	
	\author[J. Wang]{Jinhua Wang} 
	\email{wangjinhua@xmu.edu.cn}
	\address{School of Mathematical Sciences, Xiamen University, Xiamen 361005, China}

	\begin{abstract}
		We establish an extension principle for the spherically symmetric Einstein Yang--Mills system (SSEYM) with weighted $H^1$ data. The weighted $H^1$ space accommodates localized H\"older-continuous $C^{0, \ld}$ data with regularity exponents $1/4 \leq \ld \leq 1/2$. Therefore, our result further supports the conjecture that well-posedness holds for H\"{o}lder continuous data (with sufficiently many angular derivatives) in vacuum where the axis is included.  In the proof, we establish weighted energy and pointwise estimates, which together show that the H\"older singularity on the causal past cone is ultimately resolved through the extension of the solution.
	\end{abstract}
	\maketitle
	\tableofcontents

\section{Introduction}\label{intro}

The \emph{weak cosmic censorship conjecture} is a central open problem in
mathematical general relativity. In its classical formulation, it asserts,
roughly speaking, that singularities arising from generic asymptotically flat
initial data are hidden from distant observers by black hole event horizons;
in particular, the maximal future development is expected to possess a
complete future null infinity. In a series of works
\cite{Chri-91,C-BV-93,Chri-94,Chri-99}, Christodoulou established the weak
cosmic censorship conjecture for the spherically symmetric Einstein--massless
scalar field system. Subsequent progress includes results under nonsymmetric
gravitational perturbations \cite{Liu-Li-18,Li-Liu-JDG,An-aniso} and work on
the spherically symmetric Einstein--Maxwell--charged scalar field system
\cite{ACH-extension,An-Tan-WCC-EMKG}. 

A key ingredient in Christodoulou's approach is a $C^1$-extension principle associated to the
bounded variation (BV) topology. The local existence and small-data global
existence theory for the spherically symmetric Einstein--massless scalar field
system was developed in the BV topology in \cite{C-BV-93}; the instability
mechanism for naked singularities in \cite{Chri-99} relies in an essential way
on a sharp criterion for continuation of solutions. Related $C^1$-extension criteria
have since been established for other spherically symmetric matter models,
including the Einstein--Maxwell--charged scalar field system and the
Einstein--massless Vlasov system
\cite{ACH-extension,An-Tan-WCC-EMKG,Moschidis-char-ib18,Dafermos-local}. 

In this paper, we study the spherically symmetric Einstein--Yang--Mills system
(SSEYM). The EYM system is an especially interesting model for gravitational
collapse, see \cite{Li-Wang-extension1} for a brief overview. 
The analytical approach for the EYM system differs substantially from the BV
framework available for the Einstein--massless scalar field equations. In
particular, the Yang--Mills field has a singular potential, and the
methods underlying Christodoulou's BV extension criterion do not directly
transfer to the SSEYM system. In our previous work
\cite{Li-Wang-extension1}, we established local existence and an extension
principle for the SSEYM with $H^1_s$ data, using an $L^2$-based method.
The present paper develops this theory further by introducing a weighted
$H^1_s$ framework that accommodates data with lower regularity near a
distinguished point while retaining $H^1_s$ control in the other relevant
directions.

More precisely, the weighted ($H^1_s$) space considered here accommodates a class of localized Hölder-continuous initial data that are smooth away from a single point and exhibit prescribed power-law behavior near that point. The admissible regularity exponents are lower than those allowed in \cite{Li-Wang-extension1}. Our choice of data space is motivated in part by the conjecture of Rodnianski--Shlapentokh-Rothman \cite{Rod-Shl-23-Annals}, which predicts well-posedness for the vacuum Einstein equations with Hölder-continuous initial data possessing sufficiently many angular derivatives, without symmetry assumptions and even in regions containing the axis. Our extension theorem provides further evidence in support of this conjecture.

This conjecture is also of particular significance for the study of naked singularities in the absence of symmetry assumptions, since its validity would provide a well-posed framework for constructing naked-singularity solutions from localized Hölder-continuous initial data. In this regard, Christodoulou's ($k$)-self-similar naked singularities for the Einstein--scalar field system \cite{Chri-94} belong to the Hölder class. Furthermore, the instability of naked singularities has been established in the setting of Hölder-regular gravitational collapse \cite{Li-int,Li-Li-26,Li-Zhu-1,Li-Li-Zhu}. For further applications of weighted Hölder norms to the study of naked singularities, we refer to Zheng \cite{Zheng-NS-Stability-2026}, who established the stability of ($k$)-self-similar naked singularities for the Einstein--scalar field system in weighted Hölder norms.

Our method can also be applied to the case of a massless scalar field. In the spherically symmetric Einstein--massless-scalar-field setting, however, the corresponding well-posedness issue does not arise, since the localized H\"{o}lder-continuous data under consideration also belong to the BV class covered by Christodoulou's theory \cite{C-BV-93}.  This comparison is significant because the BV method used in the massless case does not directly extend to the Einstein--Yang--Mills setting, and hence a well-posedness result in the BV topology is not expected. The $L^2$-based method developed in this paper is more closely aligned with the energy-based framework for the vacuum Einstein equations.

\subsection{Main theorem}
Let $\Ga$ be the axis, namely, the set of fixed points of the symmetry group $SO(3)$, and $r$ be the area function of the group orbit, a 
$2$-sphere. Let $m$ be the Hawking mass contained within the sphere. 
To formulate the characteristic problem, we introduce double-null coordinates $(u, \, \ub)$, and denote by $C_u$ and $\Cub$ the outgoing and incoming null cones, respectively.

We formulate the SSEYM system with the gauge group $SU(2)$ in Section \ref{sec-EYM}, where the \emph{spherically symmetric purely magnetic ansatz} for the Yang--Mills potential \eqref{SS-PM-ansatz} is assumed. 
The characteristic problem of the SSEYM system involves prescribing a $C^0$ function $\p_r w|_{C_{u_0}}$ on an initial outgoing cone $C_{u_0}$ that emanates from vertex at $\Ga$. Here $w$ is related to the Yang--Mills potential \eqref{SS-PM-ansatz}. 
Throughout this paper, the $C^0$ Yang--Mills solution always refers to $\p_r w \in C^0$.
\begin{remark}\label{rk-data}
	Without loss of generality, we assume $w|_{\Ga}=1$ and set 
	\begin{equation}
		\ha:= w-1. \label{def-ahat} 
	\end{equation}
	Then \[ \frac{\ha}{r}=\frac{1}{r}\int_0^r \p_r w \, \di r'|_{C_u}. \] This suggests that instead of specifying the initial datum $w|_{C_{u_0}}$, one may equivalently prescribe $\p_r w|_{C_{u_0}}$. 
\end{remark}

For any $u_0<0$ and $u_0 < \ub_1, \ub_2 \in \mathbb{R}$, we define the domain of the quotient spacetime as
\begin{align*}
	\D(u_0, u_1; \ub_1):=&  \{ (u, \, \ub) \, | \,u_0 \leq u < u_1, \,\, u \leq \ub < \ub_1 \}. \\
	\D_{\tExt}(u_0; \, \ub_2) :={}&  \{ (u, \, \ub) \, | \,u_0 \leq u \leq 0, \,\, 0 \leq \ub \leq \ub_2 \}.  
\end{align*} In particular, we denote \[ \D(u_0; \, \ub_1) :={}  \{ (u, \, \ub) \, | \,u_0 \leq u < \ub_1, \,\, u \leq \ub < \ub_1 \}.   \]
As shown in their definitions, $\D(u_0; \, \ub_1) $ is the domain enclosed by the axis $\Ga$ and the hypersurfaces $C_{u_0}$, $\Cb_{\ub_1}$, while $\D_{\tExt}(u_0; \, \ub_2)$ is bounded by  $C_0$, $C_{u_0}$ and $\Cb_0$, $\Cb_{\ub_2}$.

We next introduce the regularity class relevant to our extension theorem, namely localized H\"{o}lder behavior along the causal past cone $\{\ub=0\}$. That is, $\widetilde{\partial_r w}$ has the form of power function at $\ub=0$. This class of function is contained in a weighted $H^1_s$ space that we define below.

To measure this behavior in a scale-invariant way, define the weight function
\beq\label{def-xi}
	\xi:=\frac{|\ub|}{|u|},
\eeq
so that $\xi$ is scale-invariant and vanishes along the incoming cone $\{\ub=0\}$.

With this weight, for two fixed constants $\ld>0$ and $s>0$, we define the following energy norms on the outgoing cone $C_u$
\ali{def-energy-space}{
	\| \p_r w \|^2_{H_{\xi, s}^1} := {}&  \int_{C_{u}  } \frac{1}{ r^{1+2s} } \( \frac{\ha^2}{r^2} + (\p_r w)^2 + \xi^{1-2\ld} (r \p_r (\p_r w))^2 \) \di r,
	}
and recall the $H^1_s$ norm defined in \cite{Li-Wang-extension1} \[\| \p_r w \|^2_{H^1_s} :=   \int_{C_{u}  } \frac{1}{ r^{1+2s} } \(  \frac{\ha^2}{r^2} + (\p_r w)^2 +  (r \p_r (\p_r w))^2  \)  \di r.\]
For any variable $A$, we define 
\begin{equation}\label{def-A0}
	A_0 :=  \lim_{\ub \rightarrow 0} A, \quad \text{and} \quad \tilde{A} := A - A_0.
\end{equation}
The parameter $\lambda$ measures the allowed loss of regularity near ${\ub=0}$, while $s$ measures the regularity near the axis ${r=0}$. The weights in $H_{\xi,s}^1$ are chosen to be consistent with the scaling of Hölder regularity of exponents $\lambda$ ($C^{0, \ld}$) near the incoming cone, that is \[  |\widetilde{\p_r w}| \lesssim \xi^{\ld} \quad \text{and} \quad |\p_r^2 w| \lesssim \xi^{\ld - 1} . \] 
Both of $H_{\xi, s}^1$ and $H^1_s$ are consistent with the H\"{o}lder continuity $C^{0,s}$ along the axis $\{r=0\}$, that is \[  |\p_r w| \lesssim r^{s} \quad \text{and} \quad |\p_r^2 w| \lesssim r^{s - 1} . \]

We now state a local existence theorem for the characteristic initial value problem of the SSEYM system. For a more comprehensive description, please refer to Theorem \ref{thm-local-w}.
\begin{theorem}\label{thm-local-w-intro}
	Fix two constants $\ld$, $s$ such that 
	\[\frac{1}{4} \leq  \ld \leq \frac{1}{2}, \quad \text{and} \quad 0 < s\leq 0.005.\] 
	Given initial data $\p_r w|_{C_{u_0}}$ with bounded $H_{\xi,s}^1 \cap C^0$ norm,  there exists $u_\ast > u_0$ such that the SSEYM system admits a unique solution $\(r, \, m, \, \al \) \in C^1 \times C^1 \times H^1_{\xi,s}$ in the domain $\D(u_0, u_\ast; \ub_1)$ for any constant $\ub_1 \in \( u_0, +\infty \)$.
\end{theorem}

	\bg{theorem}[Main theorem]\label{extension thm-w}
	Fix three constants $\ld$, $s$ and $s_1$ such that 
	\beq\label{def-ld-s-s1} 
	\frac{1}{4} \leq  \ld \leq \frac{1}{2}, \quad 0<s_1<s\leq 0.005. 
	\eeq
	Suppose we have on the domain $\D(u_0;0)$ a solution to the SSEYM system $(r, \, m, \, \p_r w) \in C^1 \times C^1 \times H_{\xi,s}^1 \cap C^0$, with the initial data satisfying $\p_r w|_{C_{u_0}} \in H^1_{\xi,s} \cap C^0$. 	There is a constant $\vep_0>0$ such that if \[ \lim_{u \rightarrow 0} \sup_{\D(u; \, 0)} \mu < \vep^2 < \vep^2_0, \] then the solution can be extended to $\D (u_0; \ub_\ast)$ for some $\ub_\ast >0$.
	
\begin{figure}[htbp]
	\centering
	\includegraphics[width=0.5\textwidth]{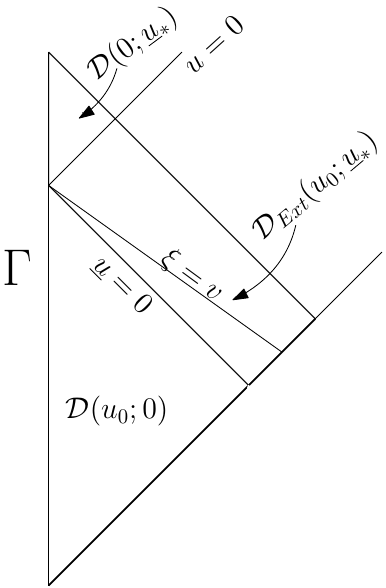}
	\caption{The domain $\D (u_0; \ub_\ast) = \D (u_0; 0) \cup \D_{\tExt}(u_0; \, \ub_\ast) \cup \D (0; \ub_\ast)$.}
	\label{fig:intro}
\end{figure}

	The domain $\D (u_0; \ub_\ast)$ is separated into three regions (Figure \ref{fig:intro})  \[ \D (u_0; \ub_\ast) = \D (u_0; 0) \cup \D_{\tExt}(u_0; \, \ub_\ast) \cup \D (0; \ub_\ast), \] where the solution admits different regularities.
	\bg{itemize}
	 \item[(i)] The solution $(r, \, m, \, \p_r w) \in C^1 \times C^1 \times H_{\xi,s}^1 \cap C^0$ in $\ove\D (u_0; 0)$, the closure of $\D (u_0; 0)$. 
	
	 \item[(ii)] The solution 
	 $(r, \, m, \, \p_r w) \in C^1 \times C^1 \times H_{\xi,s_1}^1 \cap C^0$ in  $\D_{\tExt}(u_0; \, \ub_\ast)\cap \{\xi \leq v\}$, and $(r, \, m, \, \p_r w) \in C^1 \times C^1 \times H_{s_1}^1 \cap C^0$ in  $\D_{\tExt}(u_0; \, \ub_\ast)\cap \{\xi \geq v\}$, where $v$ is a small constant.
	 
	 \item[(iii)] The solution $(r, \, m, \, \p_r w) \in C^1 \times C^1 \times H^1_{s_1} \cap C^0$ in  $\D (0; \ub_\ast)$.
\ed{itemize}
	 
In addition, we impose the following weighted regularity conditions on the initial data along $C_{u_0}$:
\[|u|^{-s}\xi^{-\lambda}\widetilde{\partial_r w}\big|{C_{u_0}}\in C^0,
\qquad
r^{1-s}\xi^{1-\lambda}\partial_r^2w\big|{C_{u_0}}\in C^0.
\]
These conditions capture the power-law H\"older behavior of $\partial_r w$ near ${\ub=0}$ and ${r=0}$, with exponents $\lambda$ and $s$, respectively.
	Then the solution in $\D (u_0; \ub_\ast)$ satisfies 
	 \alis{
	 & |\p_r w| \lesssim r^s, \,\, |\widetilde{\p_r w}|   \lesssim |u|^{s} \xi^{\ld}  \quad \text{and} \quad  |\p_r^2 w|  \lesssim r^{s-1} \xi^{\ld-1}, \quad \text{in} \,\, \ove\D (u_0; 0),\\
	 & |\widetilde{\p_r w}|   \lesssim r^{s} \xi^{\ld}  \quad \text{and} \quad |\p_r^2 w|  \lesssim r^{s-1} \xi^{\ld-1} , \quad \text{in} \,\, \D_{\tExt}(u_0; \, \ub_\ast)\cap \{\xi \leq v\},\\
	 	 & |\p_r w| \lesssim r^{s_1}  \quad \text{and} \quad |\p_r^2 w|  \lesssim r^{s_1 - 1}, \quad \text{in} \,\, \D_{\tExt}(u_0; \, \ub_\ast)\cap \{\xi \geq v\},\\
	 &  |\p_r w| \lesssim r^{s_1}  \quad \text{and} \quad |\p_r^2 w|  \lesssim r^{s_1 - 1}, \quad \text{in} \,\, \D (0; \ub_\ast).
	 } 
	\ed{theorem}
	
\begin{remark}\label{rk-main-thm}
In our previous work \cite{Li-Wang-extension1}, we used the $H_s^1$ norm, which accommodates power-law behavior of the form
\[
|\partial_r^2w|\lesssim \ub^{\lambda-1}, \quad \text{for} \,\,\lambda>\frac12.
\]
The weighted space introduced here allows the range $\frac14\leq\lambda\leq\frac12$, and thus substantially enlarges the class of admissible data.
In particular, smaller values of $\ld$ allow stronger singular behavior of the transverse derivatives near the distinguished incoming null cone. It is roughly believed the larger the H\"older exponent $\ld$, the better the well-posedness and stability are expected to be.
\end{remark}

In fact, following the proof of the extension theorem leads to the Cauchy stability theorem.
\begin{theorem}\label{intro-stability-thm-1}
	Fix two constants $\ld$, $s$ such that 
	\[\frac{1}{4} \leq  \ld \leq \frac{1}{2}, \quad \text{and} \quad 0 < s\leq 0.005.\] 
	Suppose the data $\p_r w|_{C_{u_0}}$ admit a bounded $H^1_{\xi, s}$ norm that is small enough. Then, for any $\ub_0 \in (u_0, +\infty)$ and $ u_1\in (u_0, \, \ub_0]$, there exists a unique and global solution in $\D(u_0, \, u_1; \, \ub_0)$ whose $H^1_{\xi,s}$ norm remains small.
\end{theorem}

\subsection{Main feature of the proof}

The structure of the proof of main theorem reflects the division of the domain into the regions above. The extension is constructed in two stages: we first extend the solution to the boundary of the interior region $D(u_0;0)$ while preserving the weighted $H_{\xi,s}^1$ estimates. We then use the estimates obtained there to extend the solution across the incoming null cone ${\ub=0}$ into the exterior region. In the latter step, a small loss of regularity near the axis is allowed, from $s$ to $s_1<s$.

\subsubsection{The interior: $\ove\D(u_0;0)$}

Since the proof for $\ld = 1/2$ follows essentially from the unweighted case \cite{Li-Wang-extension1}, we focus here mainly on the range $1/4 \leq \ld < 1/2$. 

The first stage requires a new energy estimate. Compared to the $H^1_s$ space \cite{Li-Wang-extension1}, we work in a $\xi$-weighted space to accommodate lower H\"older regularity along the incoming cone $\{\ub=0\}$. The factor $\xi$ is chosen such that $0 \leq \xi \leq 1$ in the interior $\ove\D(u_0;0)$. Moreover, the two endpoints $\xi=0$, $\xi=1$ represent the causal past cone $\{\ub=0\}$ and the central line $r=0$ respectively.  The main new difficulty in the interior region is to control two different types of low regularity simultaneously: the H\"older behavior along the incoming null cone $\{\ub=0\}$ and the regularity near the axis $\{r=0\}$.

To obtain the $H_{\xi,s}^1$ bound \eqref{E:def-energy-space}, it is natural to use an energy estimate with weight $\xi^{1-2 \ld}$. The difficulty is that this weight does not give favorable signs for all terms in the energy identity. Indeed, taking the weight $\mathcal{W}$ in the weighted energy identity \eqref{E:eid-sum3-w} to be $\xi^{1-2 \ld}$, we know that the signs of $\p_{\ub} \xi$ and $\p_{u} \xi$ are crucial. As evident in the following calculations,
\begin{align}
	&r \cdot \frac{\p_{\ub} \xi}{\xi} \approx - \frac{1- \xi}{\xi} \leq 0,\label{pub-xi} \\
	&r \cdot \frac{\p_u \xi}{\xi} \approx 1- \xi \geq 0, \label{pu-xi}
\end{align}
the sign of \eqref{pub-xi} is favourable, while \eqref{pu-xi} is not.
Nevertheless, the factor $\xi^{1-2 \ld}$ behaves well in the $\xi \approx 0$ region since \[ \eqref{pub-xi} \sim - \xi^{-1}, \quad \text{as} \,\, \xi \approx 0 \]  has a favourable sign with large absolute value when $\xi \approx 0$. However, as shown in its formulation \eqref{pub-xi}, \[ \eqref{pub-xi} \sim - (1-\xi), \quad \text{as} \,\, \xi \approx 1, \] degenerates at $\xi=1$. Therefore, the factor $\xi^{1-2 \ld}$ does not provide a favourable sign near $\xi\approx 1$.

The main idea is to focus on the energy estimates in the $\xi \approx 0$ region, allowing the estimate to degenerate at $\xi \approx 1$ in the first step. In the second step, we can further focus on the $\xi \approx 1$ region by using a cutoff function and the degenerate estimates obtained in the first step.
  
As a first step, we design a $\FW$ weighted energy estimate (Lemma \ref{lem-deg-ee-int}), with the weight function $\FW$ taking the form of
\beq\label{def-W}
\FW := \(\xi (1-\xi)^N \)^{ 1-2 \ld}, \quad N = 3.
\eeq
The purpose of the additional factor $(1-\xi)^{N(1-2 \ld)}$ is to improve the sign structure near $\xi \approx 1$, while retaining the favorable behavior near $\xi \approx 0$. Indeed, $\FW$ also behaves well when $\xi\approx 0$, for
\beq\label{pub-Fw}
 r \cdot \frac{\p_{\ub} \FW}{\FW} \approx - \frac{1-(N+1)\xi}{\xi} \approx -\xi^{-1}, \quad \text{as} \,\, \xi \approx 0. 
 \eeq 
Moreover, 
\beq\label{pu-Fw}
 r \cdot \frac{\p_u \FW}{\FW} \approx 1- (N+1) \xi<0, \quad\text{as} \,\, \xi \approx 1
 \eeq
  provides a favourable sign when $\xi \approx 1$ if $N>0$. That is, now $r \cdot \frac{\p_{\ub} \FW}{\FW}$ provides good signs when $\xi \approx 0$ and $r \cdot \frac{\p_u \FW}{\FW}$ provides good signs when $\xi \approx 1$. Of course, $r \cdot \frac{\p_{\ub} \FW}{\FW}$ has no good sign when $\xi \approx 1$, and $r \cdot \frac{\p_u \FW}{\FW}$ has no good sign when $\xi \approx 0$ neither. Eventually, to achieve a balance between the $\xi \approx 0$ and $\xi \approx 1$ regions, we take \[ N=3 \quad \text{in} \,\, \FW \eqref{def-W} \] so that the entire weight $\FW$ helps to yield a favourable sign in the energy identity. 
For the details, we refer to the proof leading to Lemma \ref{lem-deg-ee-int}. 

The resulting $\FW$-weighted energy estimate still degenerates at $\xi=1$, namely at the axis. Thus the second step is needed: we combine a cutoff argument with the first estimate to obtain a nondegenerate energy bound near the axis; see Lemma \ref{lem-ndeg-ee1-int}.

\subsubsection{The exterior: $\D_{\tExt}(u_0; \, \ub_\ast)$}

The second stage presents a different difficulty: the axis and the causal past cone $\{\ub=0\}$ which both cause singularities coincide at the tip $\{ u=\ub=0 \}$. This is unlike the interior region where the axis and the causal past cone $\{ \ub=0 \}$ are separated as $\xi=0$ and $\xi=1$. A key point is that we allow a small loss of regularity at the axis, replacing $s$ by $s_1<s$, to propagate the regularity along the causal past cone $\{\ub=0\}$ in the vicinity $\D_{\tExt}(u_0; \, \ub_\ast) \cap \{\xi \leq v\}$, and eventually resolve the singularity in the far away region $\D_{\tExt}(u_0; \, \ub_\ast) \cap \{\xi \geq v\}$.  
 This method also applies when the tip is a singularity of the following type \[\Om^2|_{\Cb_0} \approx r^\ka, \,\, \mu \nrightarrow 0, \quad \text{as} \,\, r|_{\Cb_0} \rightarrow 0, \] which is the behavior of the self-similar naked singularity constructed in \cite{Chri-94}. See for example related works in constructing naked singularities exterior in spherical symmetries \cite{Singh-AHP, Kehle-Cic-24}.

\subsection{Outline of this paper}

The rest of the paper is organized as follows. In Section \ref{sec-pre}, we recall the SSEYM equations, fix the double-null gauge, and derive the energy identities used throughout the paper. Section \ref{sec:3} is devoted to establishing the weighted energy and pointwise estimates in the interior region. In Section \ref{sec:4}, we construct the extension across the incoming null cone by treating the two exterior regions separately. Section \ref{sec:5} completes the proof of the main extension theorem. Finally, in Section \ref{sec-local}, we collects the local existence theorem in the weighted $H^1_s$ space.

\subsection{Acknowledgement} J. Li is supported by National Key R\&D Program of China (No. 2022YFA1005400) and NSFC (No. 12326602, 12141106). J. Wang is supported by the Fundamental Research Funds for the Central Universities (No. 20720260047) and by NSFC (No. 12271450).

\textbf{AI Declaration.} The authors used ChatGPT-6 Sol (OpenAI) for the following purposes: (i) polishing the English language of the manuscript; and (ii) checking and correcting mathematical errors (e.g., typographical and notational errors in formulas). The tool was not used to generate research ideas, proofs, or conclusions. All AI-assisted output was reviewed and verified by the authors, who take full responsibility for the content of the manuscript.

\section{Preliminaries}\label{sec-pre}

\subsection{The SSEYM equations and geometric quantities}\label{sec-EYM}

Let $(\M,g)$ be a spherically symmetric spacetime, with rotational symmetry group
$SO(3)$ and axis $\Ga$ given by the fixed points of this action. In double-null
coordinates $(u,\ub)$, the metric takes the form
\[
g=-4\Om^2\,\di u\di\ub+r^2\di\si_{S^2},
\qquad -2\Om^2=g(\p_u,\p_{\ub}),
\]
where $r$ is the area radius, defined by $\operatorname{Area}(S_{\ub,u})=4\pi r^2$;
thus $r=0$ on $\Ga$. Set
\[
h=\Om^{-2}\p_{\ub}r,\qquad \hb=\p_u r,
\qquad m=\frac r2(1+h\hb),\qquad \mu=\frac{2m}{r}.
\]
Here $m$ is the Hawking mass and $\mu$ is the mass ratio.

We impose the spherically symmetric purely magnetic $SU(2)$ Yang--Mills ansatz
\cite{BIZON-EYM-91,Choptuik-EYM-PRL}:
\begin{equation}\label{SS-PM-ansatz}
	A=w\tau_1\di\th+(\cot\th\,\tau_3+w\tau_2)\sin\th\,\di\ph,
\end{equation}
where $(\th,\ph)$ are standard coordinates on $S^2$. The curvature is
\[
F=\di A+A\wedge A
=\di w\wedge(\tau_1\di\th+\sin\th\,\tau_2\di\ph)
-(1-w^2)\tau_3\sin\th\,\di\th\wedge\di\ph.
\]
For convenience, we define the charge
\beq\label{def-charge}
Q=w^2-1.
\eeq In the double-null gauge, the SSEYM equations
can be written as \cite{Li-Wang-extension1}
\begin{subequations}
	\begin{align}
		\p_{\ub}h&=-2\Om^{-2}\frac{(\p_{\ub}w)^2}{r},\label{eq-Lh}\\
		\p_u(\Om^{-2}\hb)&=-2\Om^{-2}\frac{(\p_u w)^2}{r},\label{eq-Lb-Omhb}\\
		\p_{\ub}\hb&=-\Om^2\frac{\mu}{r}+\Om^2\frac{Q^2}{r^3},\label{eq-L-hb}\\
		\p_u(\Om^2h)&=-\Om^2\frac{\mu}{r}+\Om^2\frac{Q^2}{r^3},\label{eq-L-Omh}\\
		\p_u\p_{\ub}\ln\Om&=\Om^2\frac{\mu}{r^2}-2\Om^2\frac{Q^2}{r^4},\label{eq-L-omb}
	\end{align}
\end{subequations}
together with the Yang--Mills equation
\begin{equation}\label{YM}
	\p_u\p_{\ub}w+\Om^2\frac{Q}{r^2}w=0.
\end{equation}
The mass equations are
\begin{subequations}
	\begin{align}
		\p_{\ub}m&=\Om^2h\frac{Q^2}{2r^2}-\Om^{-2}\hb(\p_{\ub}w)^2,\label{eq-Lm}\\
		\p_um&=\hb\frac{Q^2}{2r^2}-h(\p_uw)^2.\label{eq-Lbm}
	\end{align}
\end{subequations}
A characteristic initial data set on an outgoing cone $C_{u_0}$ is given by
$(r,\Om,\p_rw)|_{C_{u_0}}$ (see Remark~\ref{rk-data}). Regularity at the axis
requires
\begin{equation}\label{bdy-condition}
	r|_{\Ga}=0,\qquad m|_{\Ga}=0,\qquad Q|_{\Ga}=0.
\end{equation}

\subsection{Gauge choice}\label{sec-gauge}
We normalize the outgoing coordinate on $C_{u_0}$ by $\ub=2r+u_0$, so that
\begin{equation}\label{gauge-ub}
	\Om^2h=\frac12\quad\text{on }C_{u_0}.
\end{equation}
We further impose the additional gauge condition
\begin{equation}\label{gauge-axis}
	u=\ub\quad\text{on }\Ga.
\end{equation}
Since $r=0$ on $\Ga$, this gauge condition implies
\begin{equation}\label{Om2h-hb-Ga}
	\Om^2h=-\hb\quad\text{on }\Ga.
\end{equation}

\subsection{Auxiliary variables and equations}\label{sec-equa}
Introduce
\begin{align}
	\al&=\Om^{-2}h^{-1}\p_{\ub}w,\label{def-al}\\
	\alp&=r\Om^{-2}h^{-1}\p_{\ub}\al,\label{def-alp}\\
	\Ph&=\frac Qr,\label{def-Ph}\\
	\Php&=r\Om^{-2}h^{-1}\p_{\ub}\Ph.\label{def-Php}
\end{align}
The mass equations imply
\begin{subequations}
	\begin{align}
		\p_{\ub}\mu&=\Om^2h\frac{\Ph^2-\mu}{r}
		+2(1-\mu)\Om^2h\frac{\al^2}{r},\label{eq-Lmu}\\
		\p_u\mu&=\hb\frac{\Ph^2-\mu}{r}-2h\frac{(\p_uw)^2}{r}.
		\label{eq-Lbmu}
	\end{align}
\end{subequations}
The Yang--Mills equation also yields
\begin{equation}\label{eq-pu-al}
	\p_u\al=-h^{-1}w\frac Q{r^2}
	+h^{-1}\left(\frac\mu r-\frac{Q^2}{r^3}\right)\al.
\end{equation}
We will use the following higher-order equation:
\begin{align}\label{eq-pu-alp}
	\p_u\alp={}&\frac{\hb}{r}\alp
	-2w^2\frac{h^{-1}}r\al+2w\frac{h^{-1}}r\Ph
	+2\frac{h^{-1}}r(\mu-\Ph^2)\alp-h^{-1}\Ph\al\nonumber\\
	&-6w\frac{h^{-1}}r\Ph\al^2
	+2\frac{h^{-1}}r(2\Ph^2-\mu)\al
	+2\frac{h^{-1}}r(1-\Ph^2)\al^3.
\end{align}
Throughout, we write $\p_r=\Om^{-2}h^{-1}\p_{\ub}$ for differentiation along outgoing null cones with respect to the area radius $r$.


\subsection{Main energy identities}\label{subsec-energ-est-H2}
In our first paper \cite[\S3.5]{Li-Wang-extension1}, we have established several energy identites\footnote{In our present paper and \cite{Li-Wang-extension1}, all the boundary terms on the axis $\Ga$ are shown to vanish, see Lemma \ref{lemm-B} for instance, we thus omit them for convenience.}. These identities will be crucial for further energy estmates, which we list as follows. Let \[0 \leq b<\frac{\sqrt{89}-9}{4}\approx0.1084\] be a real constant. 
Multiplying $2 \p_{\ub} w$ on the Yang--Mills equation \eqref{YM} leads to 
	\ali{eid-E-1}{
		&\int_{C_u} \Om^2 h \frac{\al^2}{r^{1+b}} \di \ub + \int_{\Cub} h^{-1} \frac{ \Ph^2 }{2 r^{1+b}} \di u \nnb \\
		&+ \iint_{\D} \( \frac{3+b}{2}  \frac{ \Ph^2 }{r^{2+b}} - (1+b) \frac{\al^2}{r^{2+b}} + b \mu \frac{\al^2}{r^{2+b}} \) \Om^2 \di u \di \ub \nnb \\
		={}& \int_{C_{u_0}} \Om^2 h \frac{\al^2}{r^{1+b}} \di \ub,
	}
while multiplying $2 \p_u w$ on \eqref{YM} yields
	\ali{eid-Eb-1}{
		&\int_{\Cub}  h \frac{(\p_u w)^2}{r^{1+b}} \di u + \int_{C_u} \frac{\Om^2 h}{2} \frac{ \Ph^2 }{ r^{1+b}} \di \ub \nnb \\
		& + \iint_{\D} \( (1+b)  + 2  \al^2  \) \Om^2 h^2 \frac{(\p_u w)^2}{r^{2+b}} \di u \di \ub \nnb \\
		& -  \iint_{\D}  \frac{3+b}{2} \(1-\mu\)   \Om^2 \frac{ \Ph^2 }{r^{2+b}} \di u \di \ub \nnb \\
		={}& \int_{C_{u_0}} \Om^2 h \frac{ \Ph^2 }{2 r^{1+b}} \di \ub + \iint_{\D} \frac{\Ph^2-\mu}{2}  \frac{ \Ph^2 }{r^{2+b}} \Om^2 \di u \di \ub.
	}
Using the second order equation \eqref{eq-pu-alp}, we derive the energy identity
	\ali{eid-E-2}{
		& \int_{C_u}  \frac{(\alp)^2}{2 r^{1+b}}  \Om^2 h \di \ub + \int_{\Cub} \frac{1}{r^{1+b}} \( \(   w \al - \Ph \)^2 - \(2+\frac{b}{2} \)   \Ph^2  \) h^{-1} \di u \nnb \\
		& + \iint_{\D} \frac{1-b}{2} (1-\mu)  \frac{(\alp)^2}{ r^{2+b}} \Om^2 \di u \di \ub \nnb \\
		& + \iint_{\D}  \( (5+b)  + (2+b) \Ph^2  \) \frac{\al^2}{r^{2+b}} \Om^2 \di u \di \ub \nnb \\
		& - \iint_{\D}  (3+b) \(1+\frac{b}{2} \)   \frac{\Ph^2}{r^{2+b}} \Om^2 \di u \di \ub \nnb \\
		={}& \int_{C_{u_0}}  \frac{(\alp)^2}{2 r^{1+b}}  \Om^2 h \di \ub  + \iint_{\D} \frac{ 3\mu-3\Ph^2}{2} \frac{(\alp)^2}{ r^{2+b}} \Om^2 \di u \di \ub  \nnb \\
		& + \iint_{\D}  \( 2( 1 - \Ph^2) \al^2  +  4 \Ph^2 - 2\mu  -  6 w \Ph \al  -  r \Ph \) \frac{\al \alp}{r^{2+b}}   \Om^2 \di u \di \ub \nnb \\
		& +\iint_{\D} \(  2 \(  w  r \al +  w^2 \al^2  \) - 4w \Ph  \al - (7+b) r \Ph  \)  \frac{ \al^2}{r^{2+b}} \Om^2 \di u \di \ub.
	}
	A linear combination \[  (9+2b) \eqref{E:eid-E-1} + 2 \eqref{E:eid-E-2}  + 2 \eqref{E:eid-Eb-1}, \]  leads to
	\ali{eid-sum2}{
		&\int_{C_u} \frac{ \Om^2 h }{r^{1+b}} \( (9+2b)  \al^2 + (\alp)^2 + \Ph^2 \) \di \ub \nnb\\
		& + \int_{\Cub}  \frac{h^{-1}}{r^{1+b}} \( 2 \(   w \al - \Ph \)^2 + \frac{1 }{2} \Ph^2 + 2 h^2 (\p_u w)^2 \)  \di u \nnb \\
		&+ \iint_{\D}  (1-b) \(1-\mu\)    \frac{(\alp)^2 }{r^{2+b}} \Om^2 \di u \di \ub  \nnb \\
		& + \iint_{\D} \( (1-9b-2b^2) + 2 (2+b )  \Ph^2  +  (9b+2b^2) \mu \)  \frac{\al^2 }{r^{2+b}} \Om^2 \di u \di \ub  \nnb \\
		&+ \iint_{\D}   \( \frac{3 (3+b)}{2} + ( 3+ b ) \mu   \) \frac{\Ph^2 }{r^{2+b}} \Om^2 \di u \di \ub  \nnb \\
		& + \iint_{\D} \(   2 (1+b) +  4  \al^2  \)   \frac{h^2  (\p_u w)^2 }{r^{2+b}} \Om^2 \di u \di \ub  \nnb \\
		= {}& \int_{C_{u_0}} \frac{ \Om^2 h }{r^{1+b}} \( (9+2b)  \al^2 + (\alp)^2 + \Ph^2 \) \di \ub  \nnb \\
		& + \iint_{\D}  \( \Ph^{2}-\mu \) \frac{\Ph^2}{r^{2+b}}  \Om^2 \di u \di \ub + \iint_{\D} 3\(\mu-\Ph^2\)  \frac{(\alp)^2}{ r^{2+b}} \Om^2 \di u \di \ub  \nnb \\
		& + \iint_{\D} 2 \( 2( 1 - \Ph^2) \al^2  +  4 \Ph^2 - 2\mu  -  6 w \Ph \al  -  r \Ph \) \frac{\al \alp}{r^{2+b}}   \Om^2 \di u \di \ub \nnb \\
		& +\iint_{\D} 2\(  2 \(  w  r \al +  w^2 \al^2  \) - 4w \Ph  \al - (7+b) r \Ph  \)  \frac{ \al^2}{r^{2+b}} \Om^2 \di u \di \ub.
		}

	Alternatively, \[   \(9+2b\) \eqref{E:eid-E-1} + 2 \eqref{E:eid-E-2}, \] gives rise to
		\ali{eid-sum3}{
		&\int_{C_u} \frac{ \Om^2 h }{r^{1+b}} \( (9+2b)  \al^2 + (\alp)^2   \) \di \ub \nnb\\
		& + \int_{\Cub}  \frac{h^{-1}}{r^{1+b}} \( 2 \(   w \al - \Ph \)^2 + \frac{ 1}{2} \Ph^2  \)  \di u \nnb \\
		&+ \iint_{\D} (1-b) \(1-\mu\)  \frac{(\alp)^2 }{r^{2+b}} \Om^2 \di u \di \ub + \iint_{\D}  \frac{5 (3+b)}{2} \frac{\Ph^2 }{r^{2+b}} \Om^2 \di u \di \ub \nnb \\
		& + \iint_{\D} \( (1-9b-2b^2) + 2 (2+b )  \Ph^2  +  (9b+2b^2) \mu \)  \frac{\al^2 }{r^{2+b}} \Om^2 \di u \di \ub  \nnb \\
		= {}& \int_{C_{u_0}} \frac{ \Om^2 h }{r^{1+b}} \( (9+2b)  \al^2 + (\alp)^2 \) \di \ub   + \iint_{\D} 3\(\mu-\Ph^2\)  \frac{(\alp)^2}{ r^{2+b}} \Om^2 \di u \di \ub  \nnb \\
		& + \iint_{\D} 2 \( 2( 1 - \Ph^2) \al^2  +  4 \Ph^2 - 2\mu  -  6 w \Ph \al  -  r \Ph \) \frac{\al \alp}{r^{2+b}}   \Om^2 \di u \di \ub \nnb \\
		& +\iint_{\D} 2\(  2 \(  w  r \al +  w^2 \al^2  \) - 4w \Ph  \al - (7+b) r \Ph  \)  \frac{ \al^2}{r^{2+b}} \Om^2 \di u \di \ub.
		}
We remark that if $0 \leq b<\frac{\sqrt{89}-9}{4}\approx0.1085$, and hence $1-9b-2b^2>0$, then the left-hand sides of \eqref{E:eid-sum2}-\eqref{E:eid-sum3} are both positive.	
	
Based on \eqref{E:eid-sum3},  we will in this paper introduce a weighted energy identity as follows, where the weight $\mathcal{W}$ will be carefully chosen later,
\ali{eid-sum3-w}{
	&\int_{C_u} \mathcal{W} \frac{ \Om^2 h }{r^{1+b}} \( (9+2b)  \al^2 + (\alp)^2   \) \di \ub \nnb\\
	& + \int_{\Cub} \mathcal{W} \frac{h^{-1}}{r^{1+b}} \( 2 \(   w \al - \Ph \)^2 + \frac{ 1 }{2} \Ph^2  \)  \di u \nnb \\
	& - \iint_{\D} \p_u \mathcal{W} \cdot \frac{ \Om^2 h }{r^{1+b}} \( (9+2b)  \al^2 + (\alp)^2   \)\di u \di \ub \nnb \\
	& - \iint_{\D} \p_{\ub} \mathcal{W} \frac{h^{-1}}{r^{1+b}} \( 2 \(   w \al - \Ph \)^2 + \frac{ 1 }{2} \Ph^2  \)  \di u \di \ub  \nnb \\
	&+ \iint_{\D} (1-b) \(1-\mu\) \mathcal{W} \frac{(\alp)^2 }{r^{2+b}} \Om^2 \di u \di \ub + \iint_{\D}  \frac{5 (3+b)}{2} \mathcal{W} \frac{\Ph^2 }{r^{2+b}} \Om^2 \di u \di \ub \nnb \\
	& + \iint_{\D} \mathcal{W} \( (1-9b-2b^2) + 2 (2+b )  \Ph^2  +  (9b+2b^2) \mu \)  \frac{\al^2 }{r^{2+b}} \Om^2 \di u \di \ub  \nnb \\
	= {}& \int_{C_{u_0}} \mathcal{W} \frac{ \Om^2 h }{r^{1+b}} \( (9+2b)  \al^2 + (\alp)^2 \) \di \ub   + \iint_{\D} 3 \mathcal{W} \(\mu-\Ph^2\)  \frac{(\alp)^2}{ r^{2+b}} \Om^2 \di u \di \ub  \nnb \\
	& + \iint_{\D} 2 \mathcal{W} \( 2( 1 - \Ph^2) \al^2  +  4 \Ph^2 - 2\mu  -  6 w \Ph \al  -  r \Ph \) \frac{\al \alp}{r^{2+b}}   \Om^2 \di u \di \ub \nnb \\
	& + \iint_{\D} 2 \mathcal{W} \(  2 \(  w  r \al +  w^2 \al^2  \) - 4w \Ph  \al - (7+b) r \Ph  \)  \frac{ \al^2}{r^{2+b}} \Om^2 \di u \di \ub.
}

\section{Proof of Theorem \ref{extension thm-w}: the interior} \label{sec:3}
	
	\subsection{Energy estimates theorem}\label{sec-energy-estimate-H2}
	
For notational clarifications, we define for any $u_0 < 0$, $u_0, u_1 \in \mathbb{R}$, 
	\begin{align}
		\D_{\tInt} :={}&  \{ (u, \, \ub) \, | \,u_0 \leq u < 0, \,\, u \leq \ub < 0 \}, \label{def-D1} \\
		\ove\D_{\tInt}(u_0, \, u_1) := {}&  \{ (u, \ub) \, | \, u_0 \leq u \leq u_1, \,\, u \leq \ub \leq 0 \}. \label{def-D1-1}
	\end{align}
	As shown in their definitions, $\D_{\tInt}$ is the domain enclosed by the axis $\Ga$ and the hypersurfaces $C_{u_0}$, $\Cb_{0}$, while  $\ove\D_{\tInt}(u_0, \, u_1)$ is the closed domain bounded by  the axis $\Ga$ and the hypersurfaces $C_{u_0}$, $C_{u_1}$, $\Cb_{0}$. In particular, $\ove\D_{\tInt}(u_0, \, u)$ will be simplified as $\ove\D_{\tInt}(u)$.
	
	
	Given any $u \in (u_0, 0)$ and $\ub \in (u_0, 0)$, we abbreviate the outgoing cone emanating from the vertex $C_u \cap \{  u \leq \ub^\prime \leq \ub \}$ by $C_u$, and $\Cub \cap \{  u_0 \leq u^\prime \leq  u \}$ by $\Cub$. 


Let $\ove\D_{\tInt}$ be the closure of $\D_{\tInt}$.  Recall the weight function \eqref{def-xi} which takes
	\beq\label{def-xi-int}
	 \xi = \frac{\ub}{u}, \quad \text{in} \,\, \ove\D_{\tInt}. 
	 \eeq
	
	\bg{theorem}\label{extension thm-Int}
Let $\ld$ and $s$ be two constants satisfying \[ \frac{1}{4} \leq  \ld \leq \frac{1}{2}, \quad 0<s\leq 0.005. \]
Given initial data $\al|_{C_{u_0}}$ such that the initial energy 
\[ \int_{C_{u_0} \cap \{ \ub \leq 0 \} } \frac{1}{ r^{1+2s}  } \( \Ph^2 + \al^2 + \xi^{1-2 \ld} (\alp)^2  \)  \di r,  \] is finite.
Suppose we have in the domain $\D_{\tInt}$ a solution to the SSEYM system $(r, \, m, \, \al) \in C^1 \times C^1 \times H_{\xi,s}^1 \cap C^0$.
There is a constant $\vep_0>0$ such that if \[ \lim_{u \rightarrow 0} \sup_{\D(u; \, 0)} \mu < \vep^2_0, \] then the solution $(r, \, m, \, \al)$ extends as a $C^1 \times C^1 \times H_{\xi,s}^1 \cap C^0$ solution in $\ove\D_{\tInt}$, the closure of $\D_{\tInt}$.  Moreover, the solution obeys the estimates
	\begin{equation}
		\Ph^2 +  \al^2 + \mu \lesssim  r^{2s}, \quad \text{in} \,\, \ove\D_{\tInt}, \label{Pointwise-bound} 
	\end{equation}
	and the energy bound holds for any $u_0 < u <0$ and $u_0<\ub <0$
	\ali{Energy-bound}{
			& \int_{C_u} \Om^2 h \frac{\Ph^2 +\al^2 + \xi^{1-2 \ld} (\alp)^2}{r^{1+2s}} \di \ub + \int_{\Cub} h^{-1} \frac{ \Ph^2 + h^2 (\p_u w)^2 + \xi^{1-2 \ld} \al^2}{ r^{1+2s}}  \di u \nnb  \\	
	&+ \iint_{\ove\D_{\tInt}(u)}  \( h^2 \frac{(\p_u w)^2}{r^{2+2s}} +    \xi^{1-2 \ld}   \frac{(\alp)^2  }{r^{2+2s}} \) \Om^2  \di u \di \ub \nnb \\
&+ \iint_{\ove\D_{\tInt}(u)}  \( 1+ (1-2 \ld) \xi^{-1}\) \xi^{1-2 \ld}  \frac{\al^2 + \Ph^2}{r^{2+2s}}  \Om^2  \di u \di \ub  \lesssim   I_1.
	}
Here $I_1$ denotes the size of initial data and the subscript 1 in $I_1$ denotes the number of derivatives used in the energy
norms.	

If in addition, $\al|_{C_{u_0}} \in C^{0,  \ld}$ at the point $\{\ub=0\}$, and $\al|_{C_{u_0}} \in C^{0,  s}$ at the point $\{r=0\}$, that is \[ \xi^{-\ld} \tal|_{C_{u_0}} \in C^0 \quad \text{and} \quad r^{-s} \xi^{1- \ld} \alp\big|_{C_{u_0}} \in C^0, \]   we also have the quantitative estimates \[\xi^{ - \ld} |\tal|  \lesssim |u|^s, \quad   \xi^{1- \ld}  |\alp|  \lesssim r^s, \quad \text{in} \,\, \ove\D_{\tInt}. \]	 
\ed{theorem}
In the remainder of this section, we establish the estimates needed to prove Theorem \ref{extension thm-Int}.


	We may assume $u_0<0$ is small such that 
	\begin{equation}\label{vep-int}
		\vep^2 = \sup_{\D(u_0; \, 0)} \mu < \vep^2_0.
	\end{equation}   
For notational convenience, we may define 
	\begin{equation}\label{def-vepp}
	\de := |u_0|,
\end{equation} 
which is a small constant. 

	\subsection{Continuity argument}
	We make the following bootstrap assumptions. Suppose $\Ld$ is a large constant that will be determined (depending on the initial energy). Let us assume
	\beq\label{BT-H1}
	\Ph^2 \leq  \vep^2 \Ld^2, \quad \xi^{1-2 \ld} \al^2 \leq \vep \Ld \quad \text{in} \,\, \ove\D_{\tInt},
	\eeq
	and
	\beq\label{BT-H2}
		\Big| \Om^2 h - \frac{1}{2} \Big| + \Big|  h - 2\Big| + \Big| \hb + \frac{1}{2} \Big|  \leq \de^{2s} \Ld^{2s} \quad \text{in} \,\, \ove\D_{\tInt}, 
	\eeq
	and
	\beq\label{BT-B}
	\mathcal{B}(0) \leq \Ld,
	\eeq
	where the bulk integral  is defined as
	\ali{def-B}{
	\mathcal{B}(u):= \iint_{ \ove\D_{\tInt} (u)}   & \left( \( 1+ (1-2\ld) \xi^{-1} \) \xi^{1-2 \ld}  \frac{\al^2}{r^{2+2s}} + \frac{ \Ph^2}{r^{2+2s}} \right. \nnb \\
	& \left. \qquad+\xi^{1-2\ld} \frac{(\alp)^2 }{r^{2+2s}}  + \frac{h^2  (\p_u w)^2 }{r^{2+2s}} \right)  \Om^2  \di u \di \ub
}
	Using the $(u,\rho)$ coordinate, with $\rho = \ub - u$,
	\alis{
		\mathcal{B}(u)= \int_{u_0}^{u} \int_{0}^{0- u^\prime} & \left( \( 1+ (1-2\ld)  \xi^{-1} \) \xi^{1-2 \ld}  \frac{\al^2}{r^{2+2s}} + \frac{ \Ph^2}{r^{2+2s}} \right. \\
	 & \left. \qquad+\xi^{1-2\ld} \frac{(\alp)^2 }{r^{2+2s}}  + \frac{h^2  (\p_u w)^2 }{r^{2+2s}} \right) \Om^2 \di \rho \di u^\prime. 
}  
We will show that the same inequalities with $\Ld$ being replaced by $\frac{\Ld}{2}$ holds.

In the energy estimates (Lemmas \ref{lem-ndeg-ee1-int} and \ref{lem-ndeg-int}), to treat the boundary terms on the axis, we use an argument analogous to the one presented in \cite{Shen-23-mini}. Note that, when $\ld = 1/2$, the (unweighted) energy estimates follow from \cite[Section 3.5]{Li-Wang-extension1}. Therefore, here we only concern with the case $1/4\leq  \ld < 1/2$.
\begin{lemma}\label{lemm-B}
Suppose $1/4\leq  \ld < 1/2$. Under the bootstrap assumptions \eqref{BT-H2}-\eqref{BT-B}, there exists a sequence $\ep_n \rightarrow 0^+$ such that
	\alis{
		\lim\limits_{\ep_n\rightarrow 0} \int_{u_0}^{0} \Om^2 h \( \xi^{1-2\ld}  \frac{(\alp)^2 }{r^{1+2s}} + \frac{\al^2 + \Ph^2}{r^{2+2s}}  \)\Big|_{\ub-u=\ep_n} \di u=0,\\
		\lim\limits_{\ep_n\rightarrow 0} \int_{u_0}^{0} h^{-1} \(  \xi^{1-2\ld}  \frac{\al^2 }{r^{2+2s}} + \frac{h^2  (\p_u w)^2 + \Ph^2}{r^{1+2s}} \)\Big|_{\ub-u=\ep_n} \di u=0.
	}
\end{lemma}
\bpf
Due to the bootstrap assumption \eqref{BT-H2}, and the facts $\(\ub-u\)|_{\Ga} = r|_{\Ga}=0$, we have the equivalence $\rho = \ub - u \sim r$, and hence
\alis{  \mathcal{B} (0) \sim  &	\int_{u_0}^{0} \int_{0}^{0 - u}  \left( \( 1+ (1-2\ld) \xi^{-1} \) \xi^{1-2\ld}  \frac{\al^2 }{r^{2+2s}} + \frac{ \Ph^2}{r^{2+2s}} \right. \\ 
	& \qquad \left. + \xi^{1-2\ld} \frac{(\alp)^2 }{r^{1+2s}} +  \frac{h^2  (\p_u w)^2 }{r^{1+2s}} \right) \Om^2 \frac{1}{\rho} \di \rho \di u. 
}
As a result of the bootstrap assumption \eqref{BT-B}, there is a sequence $\ep_n \rightarrow 0^+$ such that 
\alis{
0=\lim\limits_{\ep_n\rightarrow 0} \int_{u_0}^{0} \Om^2 & \left(  \( 1+ (1-2\ld) \xi^{-1} \) \xi^{1-2\ld}  \frac{\al^2}{r^{2+2s}} + \frac{ \Ph^2}{r^{2+2s}} \right. \\
& \left.  \qquad + \xi^{1-2\ld} \frac{(\alp)^2 }{r^{1+2s}} +  \frac{h^2  (\p_u w)^2 }{r^{1+2s}} \right)\Big|_{\ub-u=\ep_n} \di u.
}
In particular, when $1/4\leq  \ld < 1/2$, this lemma follows.
\epf
		
	\subsection{Preliminary estimates}\label{sec-pre-estimate-H2}
	
We collect several quantative estimates regarding to $r$.
Integrating the equation \[\p_{\ub} r = \Om^2 h\] and using the bootstrap assumption \eqref{BT-H2} and the gauge condition \eqref{gauge-axis}, we have the quantitative estimate for $r$ in terms of the null coordinates $(u, \, \ub)$,
     \beq\label{est-r}
	  \Big| r - \frac{1}{2}( \ub -u) \Big| \leq  \de^{2s} \Ld^{2s} ( \ub -u). 
	 \eeq  
Moreover, in $\ove\D_{\tInt}$,
\[r \leq \(\frac{1}{2} + \de^{2s} \Ld^{2s} \) ( |u|-|\ub|)\leq\(\frac{1}{2} + \de^{2s} \Ld^{2s} \) |u| \lesssim |u_0|.\] 
Therefore, we have
\beq\label{small-r}
r  \lesssim |u| \leq \de,  \quad \text{in} \,\, \ove\D_{\tInt}. 
\eeq

\begin{proposition}\label{prop-approx}
	With the bootstrap assumption \eqref{BT-H2}, we have\footnote{We use the notation $f=O(\vep \Ld)$ to denote that $|f|\lesssim \vep \Ld$.} in $\ove\D_{\tInt}$,
	\[ \frac{r}{|u|} = \frac{1-\xi}{2} \( 1+ O(\de^{2s} \Ld^{2s}) \) , \quad  \frac{r}{|u|} h  =  (1-\xi)  \( 1+ O(\de^{2s} \Ld^{2s} ) \). \]
\end{proposition}

\bpf
By \eqref{est-r}, we have \[\( \frac{1}{2} - \de^{2s} \Ld^{2s} \) (1-\xi ) \leq \frac{r}{|u|} \leq \( \frac{1}{2} + \de^{2s} \Ld^{2s}  \)( 1- \xi ). \]
That is, the first equality follows. Combined with the bootstrap assumption, $ h -2 = O(\de^{2s} \Ld^{2s})$, the second equality follows as well.
\epf

Finally, it follows from the bootstrap assumption \eqref{BT-H1} that
\beq\label{esti-w-1}
|w^2-1| \leq \vep \Ld r, \quad \text{in} \,\, \ove\D_{\tInt},
\eeq 
where $r$ is finite (in fact, small) in $\ove\D_{\tInt}$.

\subsection{Weighted energy estimates}
Before proceeding to the weighted energy estimates, we should first record some quantitative estimates for the weight $\xi$ defined in  \eqref{def-xi-int}. We have 
\begin{proposition}\label{prop-xi}
	In the interior $\ove\D_{\tInt}$, there is
	\[ 0 \leq \xi \leq 1, \] and 
	\alis{
	\p_{\ub} \xi &{} = - \frac{1}{r} \cdot \frac{r}{|u|} < 0,\\
	\p_{u} \xi &{} = \frac{\xi}{r} \cdot \frac{r}{|u|} \geq 0.
	}  
\end{proposition}

\bpf
This follows from straightforward calculations.
\epf

In view of propositions \ref{prop-approx}-\ref{prop-xi}, there is the following approximation
\alis{
r	\p_{\ub} \xi &{}  \approx - \frac{1-\xi}{2} \leq 0,\\
r	\p_{u} \xi &{} \approx \xi \cdot \frac{1-\xi}{2} \geq 0.
} 
These calculations show that, only $r	\p_{\ub} \xi$ provides a good sign in the energy estimates; However, the value of $r\p_{\ub} \xi$ is degenerated at $\xi=1$, which suggests the weight $\xi$ does not afford a favourale sign near $\xi=1$.

We introduce a new weight function
\beq\label{def-W-sec}
\FW := \(\xi (1-\xi)^N \)^{ 1-2\ld},
\eeq
where $N>0$ is an integer that will be determined later. As evident in the following proposition, the additional factor $(1-\xi)^{N (1-2\ld)}$ will improve the situation near $\xi=1$.

\begin{proposition}\label{prop-Fw}
	With the bootstrap assumption \eqref{BT-H2}, we have
	\alis{
		\p_u \FW ={}& (1 - 2 \ld) \FW (1-(N+1)\xi)  \frac{1}{2 r} \(1+O(\de^{2s} \Ld^{2s}) \),  \\
		\p_{\ub} \FW = {}& - (1-2 \ld) \FW \frac{1-(N+1)\xi}{ \xi }  \frac{1}{2 r} \(1+ O(\de^{2s} \Ld^{2s})\). 
	}
	
\end{proposition}

\bpf 
A straightforward calculation yields
\alis{
	\p_u \FW = {}& (1-2\ld) \FW \frac{1-(N+1)\xi}{\xi (1-\xi)} \p_u \xi \\
	={}& (1-2\ld) \FW \frac{1-(N+1)\xi}{  (1-\xi)} \frac{r}{|u|}\frac{1}{r},  \\
	\p_{\ub} \FW = {}& (1-2\ld) \FW \frac{1-(N+1)\xi}{\xi (1-\xi)} \p_{\ub} \xi \\
	={}& -(1-2\ld) \FW \frac{1-(N+1)\xi}{ \xi (1-\xi)} \frac{r}{|u|}\frac{1}{r}.
}
Then this proposition follows from Proposition \ref{prop-approx}.
\epf

With the quantitative estimates for $\FW$ in hand, we can further establish energy estimates that degenerate near $\xi=1$. Note that, when $\ld = 1/2$, the (unweighted) energy estimates follow from \cite[Section 3.5]{Li-Wang-extension1} which will replace Lemmas \ref{lem-deg-ee-int}, \ref{lem-ndeg-ee1-int} and \ref{lem-ndeg-int} below. Thus, we only have to focus on the case $1/4\leq  \ld < 1/2$.

\subsubsection{Degenerated energy estimate}
\begin{lemma}\label{lem-deg-ee-int}
Let $1/4 \leq \ld < 1/2$ and $0< s\leq 0.005$. Given the bootstrap assumption \eqref{BT-H1}-\eqref{BT-B}, we have the following energy inequality for any $u \in (u_0,\, 0)$ and $\ub \in (u_0,\, 0)$,
	\ali{eid-deg}{
		&\int_{C_u}   \xi^{1-2 \ld} (1-\xi)^{3(1-2 \ld)} \frac{ \Om^2 h }{r^{1+2s}} \(  \al^2 + (\alp)^2 \) \di \ub \nnb\\
		& + \int_{\Cub}  \xi^{1-2 \ld} (1-\xi)^{3(1-2 \ld)} \frac{h^{-1}}{r^{1+2s}} \(  \(   w \al - \Ph \)^2 + \Ph^2  \)  \di u \nnb \\
		&+ \iint_{\ove\D_{\tInt}\( u\) } \xi^{1-2 \ld} (1-\xi)^{3(1-2 \ld)} \frac{(\alp)^2 }{r^{2+2s}} \Om^2 \di u \di \ub  \nnb \\
		& + \iint_{\ove\D_{\tInt}\(u\) } \( 1+ (1-2 \ld) \xi^{-1}\) \xi^{1-2 \ld} (1-\xi)^{3(1-2 \ld)} \frac{\al^2 }{r^{2+2s}} \Om^2 \di u \di \ub  \nnb \\	
		&+ \iint_{\ove\D_{\tInt}\(u\) }   \xi^{1-2 \ld} (1-\xi)^{3(1-2 \ld)+1}  \frac{\Ph^2 }{r^{2+2s}} \Om^2 \di u \di \ub  \nnb \\		 
		\lesssim {}& \int_{C_{u_0}} \xi^{1-2 \ld} (1-\xi)^{3(1-2 \ld)} \frac{ \Om^2 h }{r^{1+2s}} \( \al^2 + (\alp)^2 \) \di \ub.
	} 
\end{lemma}

\bpf
Taking $b=2s$ and the domain $\D$ to be $\ove\D_{\tInt}(u)$ in the energy identity \eqref{E:eid-sum3-w}, we employ the weight factor $\FW$ \eqref{def-W-sec} to derive the following weighted energy identity, for any $u \in (u_0, \,0)$ and $\ub \in (u_0,\, 0)$,
\ali{eid-w-1}{
	&\int_{C_u}  \FW \frac{ \Om^2 h }{r^{1+2s} } \( (9+4s) \al^2 + (\alp)^2 \) \di \ub \nnb\\
	& + \int_{\Cub}   \FW \frac{h^{-1}}{r^{1+2s} } \( 2 \(   w \al - \Ph \)^2 +  \frac{ \Ph^2 }{2}  \)  \di u \nnb \\
	&+ \iint_{\ove\D_{\tInt}(u)} \frac{\FW }{r^{2+2s}} \( (1-2s) (\alp)^2 + (1-18s-8s^2) \al^2 \)  \Om^2 \di u \di \ub \nnb \\
	&+ \iint_{\ove\D_{\tInt}(u)}  \frac{15+10s}{2} \frac{\FW }{r^{2+2s}}  \Ph^2  \Om^2 \di u \di \ub \nnb \\	
	& - \iint_{\ove\D_{\tInt}(u)} \frac{1+O(\de^{2s} \Ld^{2s}) }{2} (1-2 \ld) \FW (1-(N+1)\xi) \Om^2 h \nnb \\
	&\qquad\qquad \cdot \frac{  (9+4s) \al^2 + (\alp)^2 }{ r^{2+2s}}  \di u \di \ub \nnb \\
	& + \iint_{\ove\D_{\tInt}(u)} \frac{1+O(\de^{2s} \Ld^{2s}) }{2} (1-2 \ld)  \FW \frac{1- (N+1) \xi}{ \xi} h^{-1} \nnb \\
	&\qquad \qquad \cdot \frac{ 4 \(   w \al - \Ph \)^2 + \Ph^2  }{ 2 r^{2+2s}}   \di u \di \ub \nnb \\		 
	= {}& \int_{C_{u_0}}  \FW \frac{ \Om^2 h }{r^{1+2s} } \( (9+4s)  \al^2 + (\alp)^2  \) \di \ub  + \Er, 
} 
where $\Er$ contains the nonlinear error terms which is bounded as
\ali{def-Er}{
 \Er \lesssim {}& \iint_{\D_{\tInt}(u)}  \FW \(  \al^2  +  \Ph^2 + \mu + |r \Ph| \) \frac{|\al \alp|}{r^{2+2s}}   \Om^2 \di u \di \ub  \nnb\\
	& +\iint_{\D_{\tInt}(u)}  \FW \( |r \al| +  |r \Ph| +  \al^2  +  \Ph^2 + \mu  \)  \frac{ \al^2}{r^{2+2s}} \Om^2 \di u \di \ub \nnb \\
	& +\iint_{\D_{\tInt}(u)}  \FW \( \Ph^2 + \mu  \)  \frac{ (\alp)^2}{r^{2+2s}} \Om^2 \di u \di \ub.
} Note that, by Lemma \ref{lemm-B}, the boundary terms on the axis vanish.

At first, let us rearrange the last term on the left-hand side of \eqref{E:eid-w-1},
\alis{
&2 \(   w \al - \Ph \)^2 + \frac{\Ph^2}{2} \\
={}& 2 w^2 \al^2 + 2 \Ph^2 - 4 w \al \Ph + \frac{\Ph^2}{2} \\
 ={}& \frac{2}{5} w^2 \al^2 + \frac{8}{5} (w\al - \frac{5}{4} \Ph)^2,
} 
so that it indeed bounds $\al^2$. Then \eqref{E:eid-w-1} becomes
\alis{
	& \int_{C_u}  \FW \frac{ \Om^2 h }{r^{1+2s} } \( (9+4s) \al^2 + (\alp)^2 \) \di \ub \nnb\\
	& + \int_{\Cub}   \FW \frac{h^{-1}}{r^{1+2s} } \( 2 \(   w \al - \Ph \)^2 + \frac{ \Ph^2 }{2}  \)  \di u \nnb \\
	& + \iint_{\ove\D_{\tInt}(u)} \frac{\FW }{r^{2+2s}} \( (1-2s) (\alp)^2 + (1-18s-8s^2) \al^2 \)  \Om^2 \di u \di \ub \nnb \\
	& + \iint_{\ove\D_{\tInt}(u)}  \frac{15+10s}{2} \frac{\FW }{r^{2+2s}}  \Ph^2  \Om^2 \di u \di \ub \nnb \\	
	& - \iint_{\ove\D_{\tInt}(u)} \frac{1+O(\de^{2s} \Ld^{2s}) }{2} (1-2 \ld) \FW (1-(N+1)\xi) \Om^2 h \nnb \\
	&\qquad\qquad \cdot \frac{  (9+4s) \al^2 + (\alp)^2 }{ r^{2+2s}}  \di u \di \ub \nnb \\
	& + \iint_{\ove\D_{\tInt} (u)} (1-2 \ld) \FW \frac{1-(N+1)\xi}{\xi} \frac{1+O(\de^{2s} \Ld^{2s}) }{2} \Om^{-2} h^{-1} \nnb \\
	& \qquad \qquad \cdot \frac{  2 w^2 \al^2 + 8 (w\al - 5/4 \Ph)^2  }{ 5 r^{2+2s}} \Om^2  \di u \di \ub \\
	= {}& \int_{C_{u_0}}  \FW \frac{ \Om^2 h }{r^{1+2s} } \( (9+4s)  \al^2 + (\alp)^2  \) \di \ub + \Er.
}
Note by the bootstrap assumption that $h -2 = O(\de^{2s} \Ld^{2s})$, and $ \Om^{-2} h^{-1} - 2 = O(\de^{2s} \Ld^{2s})$, the above identity can be further written as
\ali{LEI-interior}{
	&\int_{C_u}  \FW \frac{ \Om^2 h }{r^{1+2s} } \( (9+4s) \al^2 + (\alp)^2 \) \di \ub \nnb\\
	& + \int_{\Cub}   \FW \frac{h^{-1}}{r^{1+2s} } \( 2 \(   w \al - \Ph \)^2 + \frac{ \Ph^2 }{2}  \)  \di u \nnb \\
	&+ \iint_{\ove\D_{\tInt}(u)} \frac{\FW }{r^{2+2s}} \( (1-2s) (\alp)^2 + (1-18s-8s^2) \al^2 \)  \Om^2 \di u \di \ub \nnb \\
	&+ \iint_{\ove\D_{\tInt}(u)}  \frac{15+10s}{2} \frac{\FW }{r^{2+2s}}  \Ph^2  \Om^2 \di u \di \ub \nnb \\
	& - \iint_{\ove\D_{\tInt}(u)}  (1-2 \ld) \FW \( 1-(N+1)\xi \) \(1+O(\de^{2s} \Ld^{2s})\) \nnb \\
	& \qquad \qquad \cdot \frac{ (9+4s)  \al^2 + (\alp)^2  }{r^{2+2s}} \Om^2 \di u \di \ub \nnb \\
	& + \iint_{\ove\D_{\tInt}(u)} (1-2 \ld) \FW \frac{1-(N+1)\xi}{\xi} \(1+O(\de^{2s} \Ld^{2s})\) \nnb \\
	& \qquad \qquad \cdot \frac{  2 w^2 \al^2 + 8 (w\al - 5/4 \Ph)^2  }{ 5 r^{2+2s}} \Om^2  \di u \di \ub \nnb\\
	= {}& \int_{C_{u_0}}  \FW \frac{ \Om^2 h }{r^{1+2s} } \( (9+4s)  \al^2 + (\alp)^2  \) \di \ub + \Er.
}
In what follows, we will show that the spacetime integrals in \eqref{E:LEI-interior} (negalecting the $O(\de^{2s} \Ld^{2s})$ terms)
\alis{
	&  \iint_{\ove\D_{\tInt}(u)}   \FW \( (1-2s) \frac{(\alp)^2 }{r^{2+2s}} + (1-18s-8s^2)\frac{\al^2 }{r^{2+2s}}  \)  \Om^2 \di u \di \ub \nnb \\
	& - \iint_{\ove\D_{\tInt}(u)}  (1-2 \ld) \FW \( 1-(N+1)\xi \) \frac{  (9+4s)   \al^2 + (\alp)^2  }{r^{2+2s}} \Om^2 \di u \di \ub\nnb \\
	& + \iint_{\ove\D_{\tInt}(u)} (1-2 \ld) \FW \frac{1-(N+1)\xi}{\xi}  \frac{  2 w^2 \al^2 + 8 (w\al - 5/4 \Ph)^2  }{ 5 r^{2+2s}} \Om^2  \di u \di \ub \nnb\\
    &+ \iint_{\ove\D_{\tInt}(u)} \FW  \frac{ 15+10s }{2 }  \frac{   \Ph^2  }{  r^{2+2s}} \Om^2   \di u \di \ub 		
} is positive. Since $|w^2-1|\leq \vep \Ld r$, this is equivalent to showing that the positivity of the spacetime integrals
\ali{double-int-1}{
& \iint_{\ove\D_{\tInt}(u)} \FW    \( 1 - 2s - (1-2 \ld) \( 1-(N+1)\xi \) \) \frac{(\alp)^2 }{r^{2+2s}} \Om^2 \di u \di \ub  \nnb \\
& + \iint_{\ove\D_{\tInt}(u)} \FW \( 1-18s-8s^2 + (1-2 \ld)  \( 1-(N+1)\xi \) \(\frac{2}{5} \xi^{-1} - (9+4s) \) \) \nnb \\
& \qquad \qquad \cdot \frac{ \al^2 }{r^{2+2s}} \Om^2 \di u \di \ub \nnb \\
& + \iint_{\ove\D_{\tInt}(u)} (1-2 \ld) \FW \frac{1-(N+1)\xi}{\xi}  \frac{   8 (w\al - 5/4 \Ph)^2  }{ 5 r^{2+2s}} \Om^2  \di u \di \ub \nnb\\
&+ \iint_{\ove\D_{\tInt}(u)} \FW \frac{ 15+10s }{2 } \frac{   \Ph^2  }{  r^{2+2s}} \Om^2   \di u \di \ub.
}

For this purpose, we divide the spacetime region $\ove\D_{\tInt}(u)$ into two cases according to the value of $\xi$.

{\bf Case I}: $0 \leq\xi\leq 1/(N+1)$. 

As is evident, the coefficient of $(\alp)^2$ in \eqref{E:double-int-1} is positive, that is \[1 -2s -  (1-2 \ld) \(1-(N+1)\xi \) = 2 \ld -2s + (1-2 \ld) (N+1) \xi  >0. \] 

For the remaining terms in \eqref{E:double-int-1}, letting
\ali{def-S}{
S: &= S_\al + (1-2 \ld)  \frac{1-(N+1)\xi}{\xi} \cdot \frac{8}{5} \(w\al - \frac{5}{4} \Ph\)^2 +  \frac{ 15+10s }{2 }   \Ph^2, 
} where \[S_\al =\(  1-18s-8s^2 + (1-2 \ld)  \( 1-(N+1)\xi \) \(\frac{2}{5} \xi^{-1} - (9+4s) \) \) \al^2, \]
we aim to show that $S$ is positive. In particular, the most difficult part is to prove $S$ has a lower bound $\al^2$, up to multiplying a constant. We will devote our most effort to extracting $\al^2$ from $S$.

We take \[ N\geq3, \] then we have \[ 0 \leq \xi \leq \frac{1}{N+1} \leq \frac{1}{4}, \quad\text{in Case I},  \] and thus
\alis{
S \geq {}&  S_\al + (1-2 \ld)  \(1-(N+1)\xi \) \frac{32}{5} (w\al - \frac{5}{4} \Ph)^2  \nnb  \\
& + \(  \frac{ 15 }{2 }  +5s  \) \Ph^2 \\
= {}&  S_\al + (1-2 \ld) \(1-(N+1)\xi\) \( \frac{24}{5} (w\al - \frac{5}{4} \Ph)^2 + \frac{15}{2}  \Ph^2 \) \nnb \\
&+ (1-2 \ld) ( \(1-(N+1)\xi \)) \frac{8}{5} (w\al - \frac{5}{4} \Ph)^2 \\
&+ \((1-2 \ld)  (N+1)\xi + 2 \ld \)\frac{15}{2} \Ph^2 + 5s \Ph^2.
}
Since $2(a^2+b^2) \geq (a+b)^2$, and thus 
\alis{ 
&	\frac{24}{5} (w\al - \frac{5}{4} \Ph)^2 + \frac{15}{2}  \Ph^2  \\
={}& \frac{24}{5} \( \(w\al - \frac{5}{4} \Ph \)^2 +   \frac{25}{16} \Ph^2 \) \\
\geq & \frac{12}{5}(w \al)^2, 
}
we further obtain
\alis{
	S\geq {}& S_\al + (1-2 \ld) \(1-(N+1)\xi\) \(\frac{12}{5} (w\al)^2 + \frac{8}{5} (w\al - \frac{5}{4} \Ph)^2 \)  \\
	& + \((1-2 \ld)  (N+1)\xi + 2 \ld \)\frac{15}{2} \Ph^2 + 5s \Ph^2 \\
	= {}& S_\al + (1-2 \ld) \(1-(N+1)\xi\) \(\frac{12}{5} (w\al)^2 + \frac{8}{5} (w\al - \frac{5}{4} \Ph)^2 \) \\
	& +   (N+1)\xi \(\frac{5}{2} + 5 \) \Ph^2 + 2 \ld  \(1-(N+1)\xi \) \(\frac{5}{2} + 5 \) \Ph^2  + 5s \Ph^2 \\
	= {}& S_\al + (1-2 \ld) \(1-(N+1)\xi\) \(\frac{12}{5} (w\al)^2 + \frac{8}{5} (w\al - \frac{5}{4} \Ph)^2 \) \\
	& +  \frac{5}{2} (N+1)\xi  \Ph^2 + 5 \ld  \(1-(N+1)\xi \)   \Ph^2\\
	{}& + 10 \ld   \Ph^2 + 5(1-2 \ld)(N+1)\xi  \Ph^2  + 5s \Ph^2. 
}
Due to $1/2 \leq 2\ld$, and then $2 \ld \geq 1-2 \ld$, it follows that
\alis{
	S\geq {}& S_\al + (1-2 \ld) \(1-(N+1)\xi\) \frac{12}{5} (w\al)^2 +  \frac{5}{2} (N+1)\xi  \Ph^2 \\
	{}& + (1-2 \ld)   \(1-(N+1)\xi \)  \frac{8}{5} (w\al - \frac{5}{4} \Ph)^2 + (1-2 \ld)  \(1-(N+1)\xi \) \frac{5}{2} \Ph^2\\
	{}& + 10 \ld   \Ph^2 + 5(1-2 \ld)(N+1)\xi  \Ph^2  + 5s \Ph^2.
}
Once again, we have
\alis{
& \frac{8}{5} (w\al - \frac{5}{4} \Ph)^2 + \frac{5}{2}  \Ph^2 \\
 ={}&  \frac{8}{5} \( (w\al - \frac{5}{4} \Ph)^2 + \frac{25}{16} \Ph^2 \)  \\
 \geq {}& \frac{4}{5} (w \al)^2,
} and then, continuing with the above inequality, we arrive at
\alis{
	S\geq 
	{}& S_\al + (1-2 \ld) \(1-(N+1)\xi\) \frac{16}{5} (w\al)^2  \\
	{}& + 10 \ld   \Ph^2 + 5(1-2 \ld)(N+1)\xi  \Ph^2 +  \frac{5}{2} (N+1)\xi  \Ph^2 + 5s \Ph^2.
}
By the bootstrap assumption, $|w^2-1|\leq \vep \Ld r$, it suffices to guarantee the coefficient  of $\al^2$ \[ 1-18s-8s^2 + (1-2 \ld) \(1-(N+1)\xi\) \(  \frac{2}{5 \xi}+ \frac{16}{5} - 9 - 4s \) >0, \] for $0 \leq\xi\leq 1/(N+1)$. That is, we need to prove that for $0 \leq\xi\leq 1/(N+1)$,
\beq\label{case1-Positive}
1-18s-8s^2 + \frac{1}{5} (1-2 \ld) \((N+1)\xi -1\) \(  29 + 20s - 2 \xi^{-1} \) >0.
\eeq
Notice that, once \eqref{case1-Positive} is proved, it follows immediately that \[S \geq 10 \ld \Ph^2. \]  

To show  \eqref{case1-Positive}, noting the Cauchy-Schwarz inequality $a^2 + b^2 \geq 2 |ab|$, we have 
\alis{
	&	1-18s-8s^2 + \frac{1}{5} (1-2 \ld) \((N+1)\xi-1\) \(   29 + 20s - 2 \xi^{-1} \) \\
	={}& 1-18s-8s^2 + \frac{1}{5} (1-2 \ld) \(   (29+20s) (N+1) \xi + 2 \xi^{-1} -31 - 20s - 2N \) \\
	\geq {}& 1-18s-8s^2 + \frac{1}{5} (1-2 \ld) \( 2 \sqrt{(58+40s) (N+1)} - 31 - 20s - 2N \).
}
Since $2 \ld \geq 1/2$ and $0\leq s\leq 0.005$, we take $N=3$, then
\alis{
	& 1-18s-8s^2 + \frac{1}{5} (1-2 \ld) \( 2 \sqrt{(58+40s) (N+1)} - 31 - 20s - 2N \) \\
	={}&  1-18s-8s^2 - \frac{1}{5} (1-2 \ld) \( 37 - 2\sqrt{58 \times 4 }  \)\\
	 &  - \frac{1}{5} (1-2 \ld) \(  20s + 2\sqrt{58 \times 4 } -  2\sqrt{(58+40s) \times 4 } \) \\
	& \quad \quad \text{since} \,\,37 -  4\sqrt{58} \approx 6.5369 >0, \,\, 20s + 4\sqrt{58} -  4\sqrt{(58+40s) } \geq 0, \\
	\geq {}&  1 - \frac{1}{10} \( 37 -  4\sqrt{58} \) -18s-8s^2 -  \frac{1}{10} \(20s + 4\sqrt{58} -  4\sqrt{(58+40s) }\)  \\
	\geq {}&  1 - \frac{1}{10} \( 37 -  4\sqrt{58} \) - 0.0902-  \frac{1}{10} \(0.1 + 4\sqrt{58} -  4\sqrt{58.2}\) \\
	\approx {}& 0.3463 - 0.0902- 0.0048 = 0.2513  >0.	
} 
Then \eqref{case1-Positive} is proved when $N=3$, $1/4 \leq \ld < 1/2$ and $0\leq s\leq 0.005$. That is, \[ \al^2   \lesssim S, \quad \text{for} \,\, 0 \leq\xi\leq \frac{1}{4}. \] 
We remark that, when $\xi$ is small enough, the coefficient of $\al^2$ in \eqref{case1-Positive} 
\alis{
	& 	1-18s-8s^2 + \frac{1}{5} (1-2 \ld) \((N+1)\xi-1\) \( 29 + 20s - \frac{2}{ \xi} \) \\
	 \sim {} & \frac{2}{5} (1-2 \ld) \xi^{-1}, \quad \text{if} \,\, \xi \approx 0.
} As a consequence, we have in fact proved \[ \(1+ (1-2 \ld) \xi^{-1} \)\al^2   \lesssim S, \quad \text{for} \,\, 0 \leq\xi\leq \frac{1}{4}. \]

In summary, we have shown in Case I: $0 \leq\xi\leq \frac{1}{4}$ with $N=3$ that the spacetime integrals have a positive lower bound
\beq\label{case-I}
\iint_{\ove\D_{\tInt}(u)} \FW \(  \frac{(\alp)^2 }{r^{2+2s}}  + \( 1+ (1-2 \ld) \xi^{-1} \)  \frac{\al^2 }{r^{2+2s}}  + 
 \frac{\Ph^2 }{r^{2+2s}} \)  \Om^2 \di u \di \ub \lesssim \eqref{E:double-int-1}.   
\eeq

{\bf Case II}: $1/(N+1) < \xi \leq 1$, with $N=3$.

The coefficients of $(\alp)^2$ in \eqref{E:double-int-1} 
\alis{
	&1 - 2s -  (1-2 \ld) \(1-(N+1)\xi \) \\
	={}& 1-2s +  (1-2 \ld) \( (N+1)\xi -1 \)  \geq 1-2s 
}  is obviously positive, noting that $0 < s \leq 0.005$.
It remains to check the coefficients of $\al^2$ and $\Ph^2$ are both positive. In contrast to Case I, we have $1-(N+1)\xi <0$ in Case II. We therefore rewrite $S$ \eqref{E:def-S} as 
\alis{
S:= {}	&  S_\al - (1-2 \ld)  \frac{ (N+1)\xi -1}{\xi} \cdot \frac{8}{5} (w\al - \frac{5}{4} \Ph)^2 + \frac{ 15+10s }{2 } \Ph^2, 
} with \[ S_\al =\( 1-18s-8s^2 + (1-2 \ld)  \( (N+1)\xi - 1\) \( 9+4s  - \frac{2}{5 \xi} \)  \) \al^2. \] 
In view of \[ \(w\al - \frac{5}{4} \Ph\)^2 \leq 2 \( (w\al)^2 + \(\frac{5}{4} \Ph\)^2 \), \] we derive a lower bound for $S$,
\alis{
	S \geq {}& S_\al - (1-2 \ld) \frac{(N+1)\xi -1}{\xi}  \frac{16}{5}\( (w\al)^2 + \(\frac{5}{4} \Ph \)^2 \)  \\
	& + \frac{ 15+10s }{2 }    \Ph^2\\
	= {}&  S_\al - (1-2 \ld) \frac{(N+1)\xi -1}{\xi} \frac{16}{5} (w\al)^2 \\
	{}& - 5 (1-2 \ld) \frac{ (N+1)\xi -1}{\xi}  \Ph^2 +   \frac{15+10s}{2} \Ph^2.
}
Since $|w^2-1| \leq \vep \Ld r$, and now  in Case II: $0 \leq \( (N+1) \xi - 1 \) / \xi \leq N$, we only need to ensure the positivity of
\ali{S1-case2}{
	 {}& S_\al - (1-2 \ld) \frac{ (N+1)\xi -1}{\xi} \frac{16}{5} \al^2  \nnb \\
	{}&  - 5 (1-2 \ld) \frac{ (N+1)\xi -1}{\xi} \Ph^2 +   \frac{15+10s}{2} \Ph^2 \nnb \\
	= {}&  \( 1-18s-8s^2 + (9+4s)  (1-2 \ld) \( (N+1)\xi - 1\)   \) \al^2 \nnb \\
	{}& - \frac{18}{5} (1-2 \ld) \frac{ (N+1)\xi -1}{\xi} \al^2 \nnb \\
	{}&+ \( \frac{15+10s}{2} - 5 (1-2 \ld) \((N+1)  -\xi^{-1} \) \)  \Ph^2.
}

On one hand, due to $1 \geq 2 \ld\geq 1/2$ and $N=3$, $1/4<\xi \leq 1$, terms involving $\Ph^2$ in \eqref{E:S1-case2} are positive
\alis{
	&  \( \frac{15+10s}{2} - 5 (1-2 \ld) \((N+1)  -\xi^{-1} \) \)  \Ph^2 \\
	\geq {}&  \( \frac{15+10s}{2} - \frac{5}{2} \( 4  -\xi^{-1} \) \)  \Ph^2 \\
	= {}& \frac{5}{2} (\xi^{-1} -1)  \Ph^2 +  5s \Ph^2 \\
	\geq {}&   \frac{5}{2} (1 - \xi) \Ph^2 + 5s \Ph^2.
}
On the other hand, for the coefficient of $\al^2$ in \eqref{E:S1-case2}, we derive the lower bound,
\alis{
 &   1-18s-8s^2 + (1-2 \ld) \( (N+1)\xi - 1\) \(9+4s - \frac{18}{5 \xi}  \)    \\
\geq{}& 1 + \frac{9}{5} (1-2 \ld) \( (N+1)\xi - 1\)  \(5-2\xi^{-1} \)  -18s-8s^2 \\
={}&  1 + \frac{9}{5} (1-2 \ld) \( 5(N+1)\xi - 5 - 2 (N+1) + 2 \xi^{-1}\)   -18s-8s^2  \\
\geq {}& 1 + \frac{9}{5} (1-2 \ld) \( 2 \sqrt{10(N+1)} - 7 - 2N \)-18s-8s^2. 
}  
When $1\geq2 \ld\geq 1/2$ and $N=3$, $1/4<\xi \leq 1$, $0<s\leq 0.005$, it follows that
\alis{
& 1 + \frac{9}{5} (1-2 \ld) \( 2 \sqrt{10(N+1)} - 7 - 2N \)-18s-8s^2 \\
	={}&    1 - \frac{9}{5} (1-2 \ld) \(  13 - 2 \sqrt{40} \)-18s-8s^2\\
	& \qquad \qquad \qquad \qquad \text{since} \,\, 13 - 2 \sqrt{40} = \sqrt{169} - \sqrt{160}>0 \\
	\geq {}&    1 - \frac{9}{10} \(  13 - 2 \sqrt{40} \) - 0.0902\\
	={}&  \frac{18 \sqrt{40}}{10}  - \frac{107}{10}-0.0902  \\
	\approx{}& 0.6842-0.0902 = 0.5940 >0. 
}

Putting all the above results together, we have proved in Case II: $\frac{1}{4} < \xi \leq 1$ with $N=3$  that the spacetime integrals have a positive lower bound
\beq\label{case-II}
\iint_{\ove\D_{\tInt}(u)} \FW \(  \frac{(\alp)^2 }{r^{2+2s}}  +   \frac{\al^2 }{r^{2+2s}}  +  \(1-\xi\)
\frac{\Ph^2 }{r^{2+2s}} \)  \Om^2 \di u \di \ub \lesssim \eqref{E:double-int-1}.   
\eeq

Combining the lower bounds of the spacetime integrals in Case I and II \eqref{case-I}, \eqref{case-II} with \eqref{E:LEI-interior} and \eqref{E:def-Er}, we have established
\alis{
&\int_{C_u}  \FW \frac{ \Om^2 h }{r^{1+2s} } \( (9+4s) \al^2 + (\alp)^2 \) \di \ub \nnb\\
& + \int_{\Cub}   \FW \frac{h^{-1}}{r^{1+2s} } \( 2 \(   w \al - \Ph \)^2 + \frac{ \Ph^2 }{2}  \)  \di u \nnb \\
&+ \iint_{\ove\D_{\tInt}(u)} \FW \( \frac{(\alp)^2 }{r^{2+2s}} +   (1-\xi) \frac{\Ph^2 }{r^{2+2s}} \)\Om^2 \di u \di \ub  \nnb \\
&+ \iint_{\ove\D_{\tInt}(u)} \FW \( 1+ (1-2 \ld) \xi^{-1}\) \frac{\al^2 }{r^{2+2s}}   \Om^2 \di u \di \ub  \nnb \\	 
\lesssim {}& \int_{C_{u_0}}  \FW \frac{ \Om^2 h }{r^{1+2s}} \((9+4s)  \al^2 + (\alp)^2 \) \di \ub + \iint_{\D_{\tInt}} \FW \( \Ph^2  + \mu \)  \frac{(\alp)^2}{r^{2+2s}} \Om^2 \di u \di \ub \nnb \\
	& +  \iint_{\ove\D_{\tInt}(u)} \FW \xi^{\frac{1}{2}} \(  \Ph^2 + \al^2  +  \mu  + r |\Ph| \) \frac{   \xi^{-1} \al^2 + (\alp)^2 }{r^{2+2s}}   \Om^2 \di u \di \ub \nnb \\
	& +\iint_{\ove\D_{\tInt}(u)} \FW  \xi \(  r |\al| +  \Ph^2 + \al^2 + \mu + r |\Ph|  \)  \frac{ \xi^{-1} \al^2}{r^{2+2s}} \Om^2 \di u \di \ub.
} Since $0<1-2 \ld\leq \frac{1}{2}$ and $0\leq\xi\leq 1$ in $\ove\D_{\tInt}$, we have $\xi^{1-2 \ld}>\xi^\frac{1}{2}$. Therefore, the bootstrap assumption \eqref{BT-H1} tells that \[ \xi^\frac{1}{2} \al^2 \leq \vep \Ld \quad \text{and} \quad \xi^\frac{1}{4} |\al| \leq \sqrt{\vep \Ld}.  \] Combining with $\mu, \Ph^2\leq \vep^2 \Ld^2$, we see that the right-hand side of the above energy inequality can be obsorbed by the bulk integrals on the left-hand side. 
Thus we conclude Lemma \ref{lem-deg-ee-int}. 
\epf

The energy estimates presented in Lemma \ref{lem-deg-ee-int} is degenerated at $\xi =1$, namely, degenerated on the axis. In the following subsection, we will use Lemma \ref{lem-deg-ee-int} to  establish non-degenerate energy estimates.

\subsubsection{Nondegenerate energy estimates}
To accommodate the energy estimates in this section, we shall use a different weight factor. Define
\beq\label{def-rho}
\rho:=\frac{|\ub|}{r}.
\eeq
In particular, we have  \[\rho = \frac{-\ub}{r}, \quad \text{in} \,\, \ove\D_{\tInt}. \] 
\begin{proposition}\label{prop-rho}
	We have
	\[ 0\leq \rho <+\infty, \quad  \p_u \rho \geq 0, \quad \p_{\ub} \rho < 0, \quad \text{in} \,\, \ove\D_{\tInt}. \]   
\end{proposition}

\bpf
The conclusion follows from the calculations below 
\alis{
	\p_{\ub} \rho &{} = - \frac{1}{r} + \frac{\ub}{r^2} \Om^2 h =  - \frac{1}{r} - \frac{\rho}{r} \Om^2 h < 0, \\
	\p_{u} \rho &{} =  \frac{\ub}{r^2} \hb = \frac{\rho}{r} \cdot (-\hb) \geq 0. 
}
\epf

Based on the degenerate estimates in Lemma \ref{lem-deg-ee-int}, we are led to the non-degenerate estimates.
\begin{lemma}\label{lem-ndeg-ee1-int}
Let $1/4\leq  \ld < 1/2$ and $0< s\leq 0.005$. 
With the bootstrap assumption \eqref{BT-H1}-\eqref{BT-B}, we have
\ali{eid-ndeg}{
	&\int_{C_u} \xi^{1-2 \ld}  \frac{\al^2 + (\alp)^2}{r^{1+2s}} \Om^2 h \di \ub + \int_{\Cub}  \xi^{1-2 \ld} \frac{\al^2 +  \Ph^2 }{r^{1+2s}}  h^{-1} \di u \nnb  \\
	& + \iint_{\ove\D_{\tInt} (u)}  \(\( 1+ (1-2 \ld) \xi^{-1}\) \xi^{1-2 \ld}  \frac{\al^2 + \Ph^2  }{r^{2+2s}}  +    \xi^{1-2 \ld}   \frac{(\alp)^2 }{r^{2+2s}}\) \Om^2 \di u \di \ub \nnb \\ 
	\lesssim {}& \int_{C_{u_0}} \xi^{1-2 \ld}   \frac{ \al^2 + (\alp)^2 }{r^{1+2s}} \Om^2 h  \di \ub.
} 

\end{lemma}

\bpf
In order to focus on the energy estimates near $r=0$, that is $\rho \rightarrow +\infty$, let us introduce a cutoff function $\chi(x)$ which is defined on $[0, +\infty)$ such that
\beq\label{def-cut}
\chi(x) =
\begin{cases}
	&	0,\quad 0\leq x\leq 1, \\
	&1, \quad 2 \leq x< +\infty,
\end{cases}	
\eeq
and the derivative satisfies $|\chi^\prime| \lesssim 1$ and $\chi^\prime \geq 0$. Note that $\chi^\prime$ is supported in $1<x<2$.

With the help of \eqref{E:eid-sum3-w}, we use the cut-off function $\chi$ \eqref{def-cut} to obtain
\ali{ndeg-1}{
	&\int_{C_u}  \chi(\rho) \frac{ \Om^2 h }{r^{1+2s} } \( (9+4s) \al^2 + (\alp)^2 \) \di \ub \nnb\\
& + \int_{\Cub} \chi(\rho) \frac{h^{-1}}{r^{1+2s} } \( 2 \(   w \al - \Ph \)^2 + \frac{ \Ph^2 }{2} \)  \di u \nnb \\
&+ \iint_{\ove\D_{\tInt}(u) }  \chi(\rho) \((1-2s) (1-\mu) \frac{(\alp)^2 }{r^{2+2s}} + (1-18s-8s^2) \frac{\al^2 }{r^{2+2s}}   \)  \Om^2 \di u \di \ub \nnb \\
&+ \iint_{\ove\D_{\tInt}(u) }  \chi(\rho)  \frac{15+10s}{2} \frac{\Ph^2 }{r^{2+2s}}  \Om^2 \di u \di \ub \nnb \\
\lesssim {}& \int_{C_{u_0}}  \chi(\rho) \frac{ \Om^2 h }{r^{1+2s} } \(  (9+4s) \al^2 + (\alp)^2 \) \di \ub \nnb \\
& + \iint_{\ove\D_{\tInt}(u)}  |\chi^\prime(\rho)| (1-\mu) \frac{  (9+4s) \al^2 + (\alp)^2 }{r^{2+2s}} \Om^2  \di u \di \ub \nnb \\
& + \iint_{\ove\D_{\tInt}(u)} |\chi^\prime(\rho) |  \(  1 + \rho  \Om^2 h\) h^{-1} \frac{ 4 \(   w \al - \Ph \)^2 + \Ph^2  }{ 2 r^{2+2s}}   \di u \di \ub \nnb \\
& +\iint_{\ove\D_{\tInt}(u)}  \chi(\rho) \( \mu + \Ph^2 + \al^2 + |r \al| + |r \Ph|  \)  \frac{ \al^2 + (\alp)^2 }{r^{2+2s}} \Om^2 \di u \di \ub.
} Due to Lemma \ref{lemm-B}, the boundary terms vanish.
Note that, $\chi^\prime(\rho)$ is supported in the region $1\leq \rho \leq 2$, that is the region \[1/3-O(\de^{2s} \Ld^{2s}) \leq \xi \leq 1/2+O(\de^{2s} \Ld^{2s}). \] In other words, $\chi^\prime(\rho)$ is supported in the region where $\xi$ is away from $0$ and $1$. By the previous degenerate energy estimates (Lemma \ref{lem-deg-ee-int}), 
\begin{align*}
 &	\iint_{\ove\D_{\tInt}(u)}  |\chi^\prime(\rho)| \rho (1-\mu) \frac{ (9+4s) \al^2 + (\alp)^2 }{r^{2+2s}}  \Om^2  \di u \di \ub \\
 & + \iint_{\ove\D_{\tInt}(u)} |\chi^\prime(\rho) |  \(  1 + \rho  \Om^2 h\) h^{-1} \frac{ 4 \(   w \al - \Ph \)^2 + \Ph^2  }{ 2 r^{2+2s}}   \di u \di \ub \\
 \lesssim & \int_{C_{u_0}} \xi^{1-2 \ld} (1-\xi)^{3(1-2 \ld)} \frac{(9+4s) \al^2 + (\alp)^2 }{r^{1+2s}} \Om^2 h  \di \ub.
\end{align*}	 
Since $\chi(\rho)$ is supported in the region $\rho \geq 1$ where $\xi \geq 1/4 + O(\de^{2s} \Ld^{2s})$, and furthermore, by the bootstrap assumption \[ \al^2 + \Ph^2 + \mu  \lesssim \vep \Ld, \quad \text{if} \,\,\xi \geq 1/4 + O(\de^{2s} \Ld^{2s}). \] Then the last term in \eqref{E:ndeg-1} can be absorbed by the left-hand side, and we obtain the estimate
\alis{
	&\int_{C_u}  \chi(\rho) \frac{ \Om^2 h }{r^{1+2s}} \( \al^2 + (\alp)^2 \) \di \ub \nnb\\
	& + \int_{\Cub} \chi(\rho) \frac{h^{-1}}{r^{1+2s}} \( 2 \(   w \al - \Ph \)^2 + \frac{ \Ph^2 }{2}  \)  \di u \nnb \\
	&+ \iint_{\ove\D_{\tInt}(u)}  \chi(\rho)  \frac{(\alp)^2 + \al^2 + \Ph^2 }{r^{2+2s}} \Om^2 \di u \di \ub  \nnb \\
	\lesssim {}& \int_{C_{u_0}} \xi^{1-2\ld} (1-\xi)^{3(1-2\ld)} \frac{ \al^2 + (\alp)^2 }{r^{1+2s}} \Om^2 h  \di \ub \\
	& + \int_{C_{u_0}}  \chi(\rho) \frac{ \Om^2 h }{r^{1+2s}} \( \al^2 + (\alp)^2  \) \di \ub.
} 
which is non-degenerate when $\xi \approx 1$.
This estimate that focusing on $\xi \approx 1$ together with the degenerate estimates in Lemma \ref{lem-deg-ee-int} gives rise to
\ali{eid-ndeg-0}{
	&\int_{C_u} \xi^{1-2 \ld}  \frac{\al^2 + (\alp)^2}{r^{1+2s}} \Om^2 h \di \ub + \int_{\Cub}  \xi^{1-2 \ld} \frac{\al^2 +  \Ph^2 }{r^{1+2s}}  h^{-1} \di u \nnb  \\
	& + \iint_{\ove\D_{\tInt} (u)} \xi^{1-2 \ld}  \(\( 1+ (1-2 \ld) \xi^{-1}\)  \frac{\al^2 }{r^{2+2s}}  +  \frac{(\alp)^2 + \Ph^2 }{r^{2+2s}}\) \Om^2 \di u \di \ub \nnb \\ 
	\lesssim {}& \int_{C_{u_0}} \xi^{1-2 \ld}   \frac{ \al^2 + (\alp)^2 }{r^{1+2s}} \Om^2 h  \di \ub.
} 

In the end, looking back to the spacetime integrand in \eqref{E:eid-w-1}, we find that when $\xi \approx 0$, the term
\alis{
    & \iint_{\ove\D_{\tInt}(u) \cap \{\xi \approx 0\}} \frac{1+O(\de^{2s} \Ld^{2s}) }{2} (1-2 \ld)  \FW \frac{1- (N+1) \xi}{ \xi} h^{-1} \nnb \\
	&\qquad \qquad \cdot \frac{ 4 \(   w \al - \Ph \)^2 + \Ph^2  }{ 2 r^{2+2s}}   \di u \di \ub  \\
	\sim & \iint_{\ove\D_{\tInt}(u) \cap \{\xi \approx 0\}} (1-2 \ld) \FW   \xi^{-1}  h^{-1} \cdot \frac{ 4 \(   w \al - \Ph \)^2 + \Ph^2  }{ 2 r^{2+2s}}   \di u \di \ub. 
}
Combining with \eqref{E:eid-ndeg-0}, we thus complete the proof of this lemma.
\epf

Having established Lemma \ref{lem-ndeg-ee1-int}, we now provide the full non-degenerate estimates.
\begin{lemma}\label{lem-ndeg-int}
Let $1/4\leq  \ld \leq 1/2$ and $0< s\leq 0.005$. With the bootstrap assumption \eqref{BT-H1}-\eqref{BT-B}, we have
\ali{eid-ndeg-1}{
	&\int_{C_u} \Om^2 h \frac{\Ph^2 +\al^2 + \xi^{1-2 \ld} (\alp)^2}{r^{1+2s}} \di \ub + \int_{\Cub} h^{-1} \frac{ \Ph^2 + h^2 (\p_u w)^2 + \xi^{1-2 \ld} \al^2 }{ r^{1+2s}}  \di u \nnb \\	
	&+ \iint_{\ove\D_{\tInt}(u)}  \( \frac{\Ph^2}{r^{2+2s}}  + h^2 \frac{(\p_u w)^2}{r^{2+2s}} +    \xi^{1-2 \ld}   \frac{(\alp)^2  }{r^{2+2s}} \) \Om^2  \di u \di \ub \nnb \\
	&+ \iint_{\ove\D_{\tInt}(u)}  \( 1+ (1-2 \ld) \xi^{-1}\) \xi^{1-2 \ld}  \frac{\al^2 + \Ph^2}{r^{2+2s}}  \Om^2  \di u \di \ub \nnb \\
	\lesssim{}&  \int_{C_{u_0}}  \frac{ \Ph^2 + \al^2 + \xi^{1-2 \ld}  (\alp)^2 }{r^{1+2s}} \Om^2 h  \di \ub.
}  
\end{lemma}

\bpf 
It suffices to focus on the case $1/4\leq  \ld < 1/2$, since when $\ld = 1/2$, \eqref{E:eid-ndeg-1} follows from the unweighted energy estimates \cite[Section 3.5]{Li-Wang-extension1}. 

Due to \eqref{E:eid-ndeg}, when we take $b=2s$ in \eqref{E:eid-E-1}, it follows that
	\alis{
	&\int_{C_u} \Om^2 h \frac{\al^2}{r^{1+2s}} \di \ub + \int_{\Cub} h^{-1} \frac{ \Ph^2 }{2 r^{1+2s}} \di u \\
	& \qquad + \iint_{\ove\D_{\tInt}(u)} \frac{3+2s}{2}  \frac{ \Ph^2 }{r^{2+2s}}  \Om^2 \di u \di \ub \nnb \\
	\leq{}& \int_{C_{u_0}} \Om^2 h \frac{\al^2}{r^{1+2s}} \di \ub +  \iint_{\ove\D_{\tInt}(u)} (1+2s) \frac{\al^2}{r^{2+2s}} \Om^2 \di u \di \ub \\
	 \lesssim {} & \int_{C_{u_0}}  \frac{\al^2 + \xi^{1-2 \ld}  (\alp)^2 }{r^{1+2s}} \Om^2 h  \di \ub.
}

Additionally, we take $b=2s$ in \eqref{E:eid-Eb-1} 
to derive
	\alis{
	&\int_{\Cub}  h \frac{(\p_u w)^2}{r^{1+2s}} \di u + \int_{C_u} \frac{\Om^2 h}{2} \frac{ \Ph^2 }{ r^{1+2s}} \di \ub \nnb \\
	&+ \iint_{\ove\D_{\tInt}(u)} \( 1+2s + 2  \al^2  \) \Om^2 h^2 \frac{(\p_u w)^2}{r^{2+2s}} \di u \di \ub    \\
	\lesssim{}& \int_{C_{u_0}} \Om^2 h \frac{ \Ph^2 }{2 r^{1+2s}} \di \ub + \iint_{\ove\D_{\tInt}(u)} \frac{\Om^2}{2}  \frac{ \Ph^2 }{r^{2+2s}} \di u \di \ub\\
	 \lesssim & \int_{C_{u_0}}  \frac{ \Ph^2 + \al^2 + \xi^{1-2 \ld}  (\alp)^2 }{r^{1+2s}} \Om^2 h  \di \ub.
} 

Combining all the above estimates together, we prove this lemma.

\epf

\subsection{Pointwise estimates}\label{sec-pt-H1}
Having established the weighted energy estimates, we now derive the pointwise bounds needed to improve and close the bootstrap assumptions.

\bg{lemma}\label{lem-pw-mu}
With the bootstrap assumption \eqref{BT-H1}-\eqref{BT-B}, we have the enhanced estimates for $\mu$
\[\mu \lesssim r^{2s}, \quad \text{in} \,\, \ove\D_{\tInt}. \] Moreover, \[ \lim_{r \rightarrow 0} r^{-2s} \mu\Big|_{C_u}=0, \quad \lim_{r \rightarrow 0} r^{-2s} \mu\Big|_{\Cub}  = 0. \] 
\ed{lemma}

\bpf
Integrating \eqref{eq-Lm} along $\ub$, we have the mass formula,
\[ m= \int_{0}^r  \( \(1-\mu \)   \al^2 + \frac{\Ph^2}{2} \) \di r'|_{C_u}. \]
Since $0\leq r'\leq r$, and hence $\frac{1}{r} \leq \frac{1}{r'}$, the energy bound in Lemma \ref{lem-ndeg-int} leads to
\alis{
	\frac{m}{r^{1+2s}} \leq \int_{0}^r \frac{  \(1-\mu\)   \al^2 + \Ph^2  }{r^{\prime 1+2s}} \di r'|_{C_u} \lesssim I_1.
} 

In the same manner, we integrate \eqref{eq-Lbm} in $u$ to obtain \[\frac{m}{r^{1+2s}} \leq \int_{0}^r \frac{   \Ph^2  + \( 1-\mu\)^{-1}  h^2 (\p_u w)^2   }{r^{\prime1+2s}} \di r'|_{\Cub} \lesssim I_1.\] Taking $r\rightarrow 0$ along $C_u$ and $\Cub$ respectively, we conclude this lemma.  
\epf

We next use the energy bounds to improve the pointwise estimates for $\al$ and $\Ph$.

\bg{lemma}\label{lem-pw-al-Ph}
Let $1/4\leq  \ld \leq 1/2$ and $0< s\leq 0.005$. 
Let the initial data $\al|_{C_{u_0}} \in C^0$ be such that the initial energy 
\[ \int_{C_{u_0} \cap \D_{\tInt} } \frac{1}{ r^{1+2s}  } \( \Ph^2 + \al^2 + \xi^{1-2 \ld} (\alp)^2  \)  \di r,  \] is finite.
With the bootstrap assumption \eqref{BT-H1}-\eqref{BT-B}, we have in $\ove\D_{\tInt}$, the estimates for $\al$ and $\Ph$ are enhanced as follows
\alis{
	\Ph^2 \lesssim {}&  \mu \leq \vep^2,\\
	 \xi^{1-2 \ld} \al^2 \lesssim {}& \mu+ \mu^{\frac{1}{2}} r^{s} \lesssim \vep^2 + \vep \de^s.
} These in addition imply \[ \lim_{r \rightarrow 0} r^{-2s} \al^2 \Big|_{C_u}=0 \quad \text{and} \quad \lim_{r \rightarrow 0} r^{-2-2s} \ha^2\Big|_{C_u}=0. \]
Moreover, $\al$ and $\Ph$ are uniformly bounded,
\alis{	
	\Ph^2 \lesssim   r^{2s}  \quad &\text{and} \quad \al^2 \lesssim r^{2s},  \quad \text{in} \,\,\ove\D_{\tInt}.  
}
\ed{lemma}

\bpf
It suffices to focus only on the case $1/4\leq  \ld < 1/2$, since when $\ld = 1/2$, all the pointwise estimates follow from the unweighted case \cite[Lemma 3.6]{Li-Wang-extension1}.

We  first show that $\Ph$ is bounded. Integrating $\p_u \Ph^2$ in $u$ on each $\Cub$, and using Lemma \ref{lem-ndeg-int}
\alis{
	\frac{(w^2-1)^2}{r^2}\Big|_{u_0}^u = {}& \int_{\Cub} \( 4 w \p_u w \frac{w^2-1}{r^2} - 2 \hb \frac{(w^2-1)^2}{r^3} \) \di u \\
	\lesssim {}&  \int_{\Cub} h^{-1} \( \frac{h^2(\p_u w)^2}{r} + \frac{\Ph^2}{r} \) \di u  \lesssim I_1.
}
Therefore, $\Ph^2$ is bounded \[ \Ph^2 \lesssim \Ph^2\Big|_{C_{u_0}} + I_1, \] and it entails $r \Ph^2|_{\Ga} =0$. This enables us to integrate  $\p_r(r \Ph^2)$ in $r$ on each $C_u$ and derive
\alis{
	r  \frac{(w^2-1)^2}{r^2} = {}& \int_0^r \( 4 w \al \frac{w^2-1}{r} -  \frac{(w^2-1)^2}{r^2} \) \di r'|_{C_u} \\  
}
and thus
\[ r \Ph^2 + \int_0^r \Ph^2 \di r^\prime|_{C_u}\lesssim   \int_0^r 2 \al^2   \di r'|_{C_u} \lesssim m. \]
We eventually arrive at
\alis{
	\Ph^2 \lesssim \mu,
}
and obtain the concluding estimate for $\Ph$ with the help of Lemma \ref{lem-pw-mu}.

We next come to $\al$. 
Multiplying with $2 \xi^{1-2 \ld} \al$ on \eqref{eq-pu-al} yields 
\alis{
	\p_u \( \xi^{1-2 \ld} \al^2 \)  = {}& (1-2 \ld) \frac{r}{|u|} \xi^{1-2 \ld} \frac{\al^2}{r} \\
	&\quad+  \frac{\xi^{1-2 \ld}}{r} \(-2  h^{-1}  w \Ph \al+ 2 h^{-1}  \(  \mu -  \Ph^2  \) \al^2  \). 
}
We then  integrate in $u$ on each $\Cub$, and use the energy bound in Lemma \ref{lem-ndeg-int} to derive
\alis{
	\big| \xi^{1-2 \ld} \al^2 - \xi^{1-2 \ld} \al^2 |_{ C_{u_0} }  \big|  
	\lesssim {}& \int_{\Cub} \xi^{1-2 \ld} h^{-1} \frac{\Ph^2 + \al^2}{r} \di u \\
	\lesssim {}& I_1,
} noting that by Proposition \ref{prop-approx}, $\frac{r}{|u|} h \sim (1-\xi)$ is bounded. 
We have obtained a preliminary estimate for $\al$, \[ \xi^{1-2 \ld} \al^2 \lesssim \xi^{1-2 \ld} \al^2 |_{ C_{u_0}}  + I_1. \] 

Based on the boundedness of $\xi^{1-2 \ld} \al^2$, we can further refine its estimate. Noting that the boundedness of $\xi^{1-2 \ld} \al^2$ tells $r \xi^{1-2 \ld} \al^2|_{\Ga} =0$, we integrate $\p_r (r \xi^{1-2 \ld} \al^2)$ in $r$ on each $C_u$ to yield 
\alis{
	&	r \xi^{1-2 \ld} \al^2 + \int_0^r (1-2 \ld)\Om^{-2} h^{-1} \frac{r}{|u|} \xi^{-2 \ld} \al^2 \di r'|_{C_u}  \\
	={}&   \int_0^r \xi^{1-2 \ld} \( \al^2 + 2\al \alp \) \di r'|_{C_u} \\
	\lesssim {}&  \int_0^r \xi^{1-2 \ld} \al^2 \di r'|_{C_u} + \( \int_0^r \xi^{1-2 \ld} \al^2 \di  r'|_{C_u}  \)^{\frac{1}{2}}\\
	&\qquad \qquad \cdot \( \int_{0}^r \xi^{1-2 \ld} (\alp)^2 \di  r'|_{C_u}  \)^{\frac{1}{2}} \\
	\lesssim {}& m +   m^{\frac{1}{2}} r^{\frac{1+2s}{2}} I_1^{\frac{1}{2}}.
}
Here in the last inequality,  we have used the energy bound in Lemma \ref{lem-ndeg-int}. 
As a result, 
\[ \xi^{1-2 \ld} \al^2 \lesssim \mu+ \mu^{\frac{1}{2}} r^{s}, \] 
which suggests \[\al^2 \lesssim \mu+ \mu^{\frac{1}{2}} r^{s}, \quad \text{if} \,\,\xi \geq 1/2. \] This  further implies $\lim\limits_{x\rightarrow 0} r^{-2s} \al^2(u, u+x)=0$, since $\lim\limits_{x\rightarrow 0} r^{-2s} \mu(u, u+x)=0$.
We  then integrate $\p_{\ub} ( \xi^{1-2 \ld} r^{-2s} \al^2)$ in $\ub$ on each $C_u$ to yield 
\alis{
	& \xi^{1-2 \ld} r^{-2s} \al^2 + \int_u^{\ub}  \((1-2 \ld) \frac{r}{|u|} \xi^{-1} + 2s \Om^2 h\) \xi^{1-2 \ld}  r^{-1-2s} \al^2 \di \ub'|_{C_u}  \\
	={}&   \int_u^{\ub} \xi^{1-2 \ld}  2 r^{-1-2s} \al \alp \Om^2 h \,\di \ub'|_{C_u} \\
	\lesssim {}& \( \int_{C_u} r^{-1-2s} \xi^{1-2 \ld} \al^2 \Om^2 h \, \di \ub'  \)^{\frac{1}{2}}\cdot \( \int_{C_u} r^{-1-2s} \xi^{1-2 \ld} (\alp)^2 \Om^2 h \, \di  \ub'  \)^{\frac{1}{2}} \\
	\lesssim {}& I_1.
} Here the energy bound in Lemma \ref{lem-ndeg-int} is used. Due to Proposition \ref{prop-approx}, $\frac{r}{|u|} h \sim (1-\xi)$,
the above estimate implies as well that \[ r^{-2s}\al^2 \lesssim I_1, \quad \text{if} \,\, \xi \geq 1/2, \] and \[ \int_{C_u} (1-2 \ld)\Om^{2} h r^{-1-2s} \(1-\xi\) \xi^{-2 \ld} \al^2 \di \ub' \lesssim I_1. \] 

Now we restrict ourself in the region $\xi \leq 1/2$ and integrate in $\ub$ along each $C_u$ to obtain, 
\alis{  & r^{-2s}\al^2|_{C_u} + \int_{C_u \cap \{\xi \leq 1/2\}}  2s r^{-1-2s} \al^2 \di r' \\
	 ={}& r^{-2s}\al^2 |_{C_u \cap \{\xi = 1/2\}} +  \int_{C_u \cap \{\xi \leq 1/2\}}  2 r^{-1-2s} \al \alp  \di r'. 
} The Cauchy-schwarz inequality tells that
\alis{
	& \int_{C_u \cap \{\xi \leq 1/2\}}  2 r^{-1-2s} \al \alp  \di r' \\
	\lesssim &  \( \int_{C_u \cap \{\xi \leq 1/2\}} r^{-1-2s} \xi^{2 \ld -1} \al^2 \di  r' \)^{\frac{1}{2}}\cdot \( \int_{C_u \cap \{\xi \leq 1/2\}}  r^{-1-2s} \xi^{1-2 \ld} (\alp)^2 \di  r'  \)^{\frac{1}{2}}.
}
Since $1/4 \leq \ld < 1/2$ and hence $0<1-2\ld \leq 2 \ld$, then in the region $0\leq \xi \leq 1/2$, $\xi^{2\ld -1} \leq \xi^{-2\ld}$, therefore
\alis{
	& \int_{C_u \cap \{\xi \leq 1/2\}} r^{-1-2s} \xi^{2 \ld -1} \al^2 \di  r'  \\
	\lesssim{}& \int_{C_u} r^{-1-2s} \(1-\xi\) \xi^{-2 \ld} \al^2 \di r' \lesssim I_1.
} As a consequence, we have \[ r^{-2s} \al^2 \lesssim I_1, \quad \text{if} \,\, 0 \leq \xi \leq 1/2. \] 
Combining with the previous estimate for $\al^2$ in the region $\xi \geq 1/2$, we derived the uniform pointwise estimate for $\al$. This lemma is concluded.

\epf

In what follows, we shall estimate the variables associated with the geometry.

\begin{lemma}\label{lem-geo}
	Given the assumptions in Lemma \ref{lem-pw-al-Ph}, the following estimates hold in $\ove\D_{\tInt}$,
	\[
	\Big|\Om^2 h - \frac{1}{2} \Big| + \Big| \hb + \frac{1}{2} \Big| + |h-2| \lesssim \de^{2s}. 
	\]
\end{lemma}

\bpf
We begin with some integral bounds for $\mu$.

Denote $r_0 = r(u_0, \, \ub)$. Based on \eqref{eq-Lbmu}, an integration along each $\Cub$ yields
\ali{ibp-Lbm}{
	& \mu \Big|_{r}^{r_0} + \int_{r}^{r_0} \frac{\mu}{r^{\prime }} \di r^\prime|_{\Cub} \nnb\\
	={}& \int_{\Cub}  \( 2 h^2 \frac{ ( \p_{u} w)^2 }{r} + \( 1-  \mu \) \frac{\Ph^2}{r} \) h^{-1} \di u \nnb \\
	 \lesssim {}& r_0^{2s} I_1 \lesssim \de^{2s},
} 
where we use the energy bound in Lemma \ref{lem-ndeg-int} in the last inequality.
Since $ \mu \lesssim r^{2s} \lesssim \de^{2s}$, it follows that
\beq\label{bound-mu-H1-Cub}
\int_{\Cub} (1 - \mu) \frac{\mu}{r} h^{-1}\di u = \int_{r}^{r_0} \frac{\mu}{r^\prime} \di r^\prime \big|_{\Cub} \lesssim  r_0^{2s} \lesssim \de^{2s} 
\eeq
along each incoming cone $\Cub \cap \ove\D_{\tInt}$, $\ub \in (u_0, \, 0]$. 

In the same manner, due to \eqref{eq-Lmu}, there is, along each $C_u \cap \ove\D_{\tInt}$, $u \in [u_0, 0]$, 
\ali{ibp-Lm}{
	& \mu \Big|_{0}^r + \int_{0}^r \frac{\mu}{r^{\prime }} \di r^\prime|_{C_u} \nnb \\
	={}& \int_{0}^r  \( 2 \(1-  \mu \) \frac{\al^2}{r^\prime} + \frac{\Ph^2}{r^\prime} \) \di r^\prime|_{C_u} \lesssim r^{2s} I_1 \lesssim \de^{2s},
}
which leads to
\beq\label{bound-mu-H1-Cu}
\int_{C_u} \frac{\mu}{r} \Om^2 h \, \di \ub = \int_{0}^r \frac{\mu}{r^\prime} \di r^\prime\big|_{C_u} \lesssim r^{2s} \lesssim  \de^{2s}
\eeq
along each outgoing cone $C_u \cap \ove\D_{\tInt}$, $u \in [u_0, \, 0]$. 

Now to prove this lemma, let us start with the estimate for $\ln (\Om^2 h)$. We rewrite the equation \eqref{eq-L-Omh} alternatively as
\[ \p_u  \ln (\Om^2 h) =  - h^{-1} \( \frac{\mu}{r} - \frac{\Ph^2}{r}\). \]
Using the gauge choice \eqref{gauge-ub}, the integral bound \eqref{bound-mu-H1-Cub} and the energy bound in Lemma \ref{lem-ndeg-int}, integration yields,
\[ \Big| \ln \( 2\Om^2 h  \)   \Big|  \lesssim  \int^u_{u_0} \( \frac{\mu}{r} + \frac{\Ph^2}{r} \)  h^{-1}  \di u \lesssim  r_0^{2s} \lesssim \de^{2s}. \]
We have \[ \Big|\Om^2 h - \frac{1}{2} \Big| \lesssim \de^{2s}. \]

Next, the equation  \eqref{eq-L-hb} indicates \[ \p_{\ub} \( \ln(-\hb) \) =  \frac{\Om^2 h}{1-\mu}  \(\frac{\mu}{r} - \frac{\Ph^2}{r} \) \] which, together with the energy bound in Lemma \ref{lem-ndeg-int} and \eqref{bound-mu-H1-Cu} leads to \[ | \ln(- \hb)|_{\Ga} - \ln(- \hb) | \lesssim \int_{0}^r  \(\frac{\mu}{r^\prime} + \frac{\Ph^2}{r^\prime} \)  \di r^\prime|_{C_u} \lesssim r^{2s} \lesssim  \de^{2s}. \] Noting the value of $\ln(- \hb)|_{\Ga}$ \eqref{Om2h-hb-Ga}, we then obtain the bound for $ | \ln (-\hb) |$, 
and \[ \Big| \hb + \frac{1}{2} \Big| \lesssim \de^{2s}. \]

In the end, the equation \eqref{eq-Lh} gives rise to  \[ \p_{\ub} \ln h = - 2\Om^2 h \frac{\al^2}{r}, \] and as a consequence of the energy bound in Lemma \ref{lem-ndeg-int},  \[ | \ln h|_{\Ga} - \ln h| \lesssim \int_{0}^r   \frac{\al^2}{r^\prime} \di r^\prime|_{C_u} \lesssim r^{2s} \lesssim \de^{2s}. \] In view of Lemma \ref{lem-pw-mu}, $1+h \hb|_{\Ga} = \mu|_{\Ga}  =0$, and hence $h|_{\Ga} = - \hb^{-1}|_{\Ga} = (\Om^2 h)^{-1}|_{\Ga}$, the estimate for $\ln h$ is justified. 
We proved \[ |h - 2| \lesssim \de^{2s}. \]

\epf

By virtue of Lemmas \ref{lem-ndeg-int}-\ref{lem-geo}, we have improved the bootstrap assumption \eqref{BT-H1}-\eqref{BT-B} and hence close the bootstrap argument.

With the bootstrap argument closed, we turn to the additional pointwise estimates needed for the regularity conclusions of the theorem.

\bg{proposition}\label{prop-al-imporve}
	Given the assumptions in Lemma \ref{lem-pw-al-Ph}, we also have \[ |\p_u w|^2  \lesssim r^{2s}. \]
\ed{proposition}

\bpf

The fact $u=\ub$ on $\Ga$ and the boundary condition $w|_{\Ga}=\pm 1$, plus Proposition \ref{prop-al-imporve} entail \[ \p_u w|_{\Ga} = - \p_{\ub} w|_{\Ga}=0. \] Now we can integrate the Yang-Mills equation \eqref{YM} from the axis and use the $L^\infty$ estimate for $\Ph$ (Lemma \ref{lem-pw-al-Ph}) to conclude (noting that $s>0$)
\alis{
	|\p_u w | \lesssim {}& |\p_u w|_{\Ga} + \int_0^r h^{-1} |w| \frac{|\Ph|}{r^\prime} \di r^\prime|_{C_u} \\
	\lesssim {}&  \int_0^r   \frac{1}{r^{\prime 1-s}} \di r^\prime|_{C_u}  \lesssim  r^{s}.
}
\epf


\bg{proposition}\label{lem-alp}
	Given the assumptions in Lemma \ref{lem-pw-al-Ph}, if in addition, \[ r^{-2s} \xi^{2-2 \ld} (\alp)^2\big|_{C_{u_0}} \leq I_1, \] is bounded, we also have \[ r^{-2s} \xi^{2-2 \ld} (\alp)^2 \lesssim I_1, \quad \text{in} \,\, \ove\D_{\tInt}. \]
\ed{proposition}

\bpf
Integrate the second order equation \eqref{eq-pu-alp} along $\p_u$, 
\alis{
	& r^{-2s} \xi^{2-2 \ld} (\alp)^2\big|_{u_0}^u - \int_{\Cub} \p_u \xi^{2-2 \ld} (\alp)^2 r^{-2s} \di u  \\
	& \qquad \qquad- \int_{\Cub} \(2-2s\) \hb h \frac{ h^{-1}}{r^{1+2s} } (\alp)^2 \xi^{2-2 \ld}  \di u \\
	\lesssim{}& \int_{\Cub} \( 1 +  |r \Ph| + \mu + \al^2 + \Ph^2 \)  h^{-1} \xi^{2-2 \ld} \frac{ |\al \alp|}{r^{1+2s}} \di u  \\
	& + \int_{\Cub}  h^{-1} \xi^{2-2 \ld} \frac{  |\Ph \alp|}{r^{1+2s}} \di u  +  \int_{\Cub} \( \mu + \Ph^2\)  h^{-1} \xi^{2-2 \ld} \frac{ |\alp|^2}{r^{1+2s}} \di u.
} By the Cauchy-Schwarz inequality, and Proposition \ref{prop-approx},
\alis{
    & r^{-2s} \xi^{2-2 \ld}  (\alp)^2 + \int_{\Cub} \(2 \ld-2s\)     \xi^{2-2 \ld} \frac{ (\alp)^2}{r^{1+2s} } h^{-1} \di u  \\
	\lesssim{}& r^{-2s} \xi^{2-2 \ld} (\alp)^2\big|_{u_0}  + c^{-1} \int_{\Cub} \xi^{2-2 \ld} h^{-1} \frac{\Ph^2}{r^{1+2s} } \di u \\
	& + c^{-1} \int_{\Cub} \( 1 + \al^2 + \mu  + \Ph^2 + |\Ph| \) \xi^{\frac{1}{2}} \cdot \xi^{1-2 \ld} h^{-1}  \frac{\al^2}{r^{1+2s} } \di u \\
	& +   \int_{\Cub} \( c+ \al^2 \xi^{\frac{1}{2}} + \mu + \Ph^2 \) \xi^{2-2 \ld} h^{-1}  \frac{(\alp)^2}{r^{1+2s} } \di u,
}
where $c$ is a small constant to be chosen.
Noting that $1/2 \leq 2 \ld \leq 1$, $0 \leq \xi \leq 1$, we have, by Lemma \ref{lem-pw-al-Ph} \[ \al^2 \xi^{\frac{1}{2}} \leq \al^2 \xi^{1-2 \ld} \lesssim r^{2s} \leq \de^{2s}. \]
Therefore, we choose $c<2\ld-2s$ to be small, so that the last term in the above inequality can be absorbed by the left-hand side. It then follows from the energy estimates (Lemma \ref{lem-ndeg-int}) that
\alis{
	& r^{-2s} \xi^{2-2 \ld} (\alp)^2 + \int_{\Cub} \xi^{2-2 \ld} \frac{ (\alp)^2}{r^{1+2s} } h^{-1} \di u  \\
	\lesssim {}& r^{-2s} \xi^{2-2 \ld} (\alp)^2\big|_{u_0} + \int_{\Cub}  h^{-1} \( \xi^{1-2 \ld} \frac{\al^2}{r^{1+2s} } + \xi^{2-2 \ld} \frac{\Ph^2}{r^{1+2s} }  \) \di u \\
	 \lesssim {}& I_1.
} 

\epf

Recall from the definition \eqref{def-A0} that \[\tal = \al - \lim_{\ub \rightarrow 0} \al. \] 
\bg{proposition}\label{pro-tal-Int}
Given the assumption in Lemma \ref{lem-pw-al-Ph}, if we additionally assume \[ | u_0^{-s} \xi^{- \ld}  \tal|_{C_{u_0}} \lesssim I_0, \] then \[ |u|^{-s} \xi^{-\ld} |\tal| \lesssim I_0, \quad \text{in} \,\, \ove\D_{\tInt}. \]
\ed{proposition}

\bpf
The estimate $\al^2 \lesssim r^{2s}$ (Lemma \ref{lem-pw-al-Ph}) together with the fact \eqref{small-r} $r \lesssim |u|$ suggests \[ |\xi^{-\ld} \tal| \lesssim |u|^{s}, \quad \text{if} \,\, \xi > 1/2. \]  Thus we only have to focus in the region $\xi \leq 1/2$, where there is the equivalence $r \sim |u|$.
 
Before going into $\tal$, we need to estimate $|\tih|, \, |\thb|$ and $ |\tPh|, \, |\tmu|$ a priori.
 We list their equations as follows (see subsection \ref{sec-equa})
\ali{eq-tilde}{
	\p_{\ub} \tmu = {}& \( \Ph^2 - \mu \) \frac{\Om^2 h}{ r} + 2 (1-\mu) \al^2 \frac{\Om^2 h}{r},\nnb \\
	\p_{\ub} \tPh ={}& \frac{\Om^2 h}{r} \( - \Ph + 2 w \al \), \nnb\\
	\p_{\ub} \ln \frac{h}{h_0}  = {}& -2  \al^{2} \frac{\Om^2 h }{r}, \nnb \\
	\p_{\ub} \ln \frac{\hb}{\hb_0}  = {}&  \frac{ \mu - \Ph^2 }{1-\mu} \frac{\Om^2 h}{r}.
}
By Lemmas \ref{lem-pw-mu}-\ref{lem-pw-al-Ph} and Proposition \ref{prop-al-imporve}, we have in the region $\xi \leq 1/2$ that
\alis{
	& |\p_{\ub}\tPh|,\, |\p_{\ub} \tmu|, \, \Big| \p_{\ub} \ln \frac{h}{h_0} \Big|, \, \Big|\p_{\ub} \ln \frac{\hb}{\hb_0} \Big| \lesssim   \frac{|u|^{s}}{|u|}. 
}
Thus an integration yields
\[|\tPh|, \, |\tmu|, \, \big| \ln \frac{h}{h_0} \big|,  \,\big|  \ln \frac{\hb}{\hb_0} \big|  \lesssim  \xi |u|^{s}.\]
Since $|e^v-1| \lesssim |v| e^{|v|}$, it follows that
\[\big| \frac{\tih}{h_0} \big| + \big| \frac{\thb}{\hb_0} \big| \lesssim  \xi |u|^{s}. \]
In summary, we have proved
\beq\label{improve-R11-YM-int}
|\tPh|, \, |\tmu|, \, | \tih |,  \, | \thb |  \lesssim \xi |u|^{s}. 
\eeq

Moreover, we have
\beq\label{improve-R10-YM-int}  
0\leq \frac{|\tilde r|}{r} = \frac{r_0 - r}{r}  \lesssim \xi, \quad \text{if} \,\, \xi \leq \frac{1}{2}. 
\eeq
This is because $\p_{\ub} (r_0-r) = -\Om^2 h \leq 0$, $\Om^2 h \sim 1$, and $r \sim |u|$ if $0 \leq \xi \leq \frac{1}{2}$. 

In the end, we come to the estimate for $\tal$.

Using the Yang--Mills equation \eqref{eq-pu-al} and the estimates \eqref{improve-R10-YM-int} and \eqref{improve-R11-YM-int}, we have
\ali{eq-tal}{
	\p_u \tal = {}&  h^{-1} \frac{\mu - \Ph^2}{r} \al - h^{-1} w \frac{\Ph}{r} -  h_0^{-1} \frac{\mu_0 - \Ph^2_0}{r_0} \al_0 + h_0^{-1} w_0 \frac{\Ph_0}{r_0}  \nnb \\
	= {} & h^{-1} \frac{\mu - \Ph^2}{r} \tal + \tX,  \quad \text{with} \,\,  |\tX| \lesssim   \frac{ \xi |u|^{s}}{|u|} \,\, \text{when} \,\,r \sim |u|.
} 
Note that in the region $\{\xi \leq \frac{1}{2}\} \cap \ove\D_{\tInt}$, $r \sim |u|$, thus \[\xi = \frac{-\ub}{|u|} \sim \frac{-\ub}{r}=\rho. \] In the following, we will use the weight $\rho$ instead of $\xi$ for simplicity. 
Multiplying $2 \rho^{-2 \ld} \tal$ ($1/2 \leq 2 \ld \leq 1$) on \eqref{E:eq-tal}, we derive the identity
\[\p_u \( r^{-2s} \rho^{-2 \ld} \tal^2 \) + 2 \(  \ld - s -  \frac{\mu - \Ph^2 }{1-\mu} \) \rho^{-2 \ld} (-\hb) \frac{ \tal^2}{r^{1+2s}} = 2 r^{-2s} \rho^{-2 \ld} \tal \cdot \tX.  \] 
Since $s<  \ld$ and $\mu + \Ph^2 \lesssim \vep^2$ is small enough, an integration in $u$ with the Cauchy-Schwarz inequality leads to
\alis{
	& r^{-2s} \rho^{-2 \ld} \tal^2 + \int_{u_0}^u \(  \ld -  s \) \rho^{-2 \ld} (-\hb) \frac{ \tal^2}{r^{1+2s}} \di u^\prime \\
	\lesssim {}& I_0 + \int_{u_0}^u   \rho^{- 2 \ld} \frac{\rho^2}{|u^\prime|} \di u^\prime \\
	\lesssim {}& I_0 +  \ub^{2-2 \ld} |u|^{2 \ld-2} \leq I_0 +  \xi^{2-2 \ld},
} where we have used the data assumption $| |u_0|^{-s} \xi^{- \ld} \tal|_{C_{u_0}} \lesssim 1$ and $r \sim |u_0|$ on $C_{u_0} \cap \D_{\tInt} \cap \{\xi \leq 1/2\}$. Note that we have absorbed small constant by the left-hand side. 
It follows that
\beq\label{esti-tal-R1-ld-int} 
|\tal|^2 \lesssim  |u|^{2s} \xi^{2 \ld}, \quad \text{if} \,\, 0 \leq \xi \leq \frac{1}{2}. 
\eeq
We complete the proof.
\epf

\section{Proof of Theorem \ref{extension thm-w}: the exterior}\label{sec:4}
We now turn to the second stage of the extension, namely the exterior region $\{ \ub \geq 0 \}$. We only focus on a small neighbourhood of the tip $\{u=\ub=0\}$. Thus we assume $u_0$ is small. 
We define 
\beq\label{def-Dext}
	\D_{\tExt} (u_0; \ub^\ast) :=  \{ (u, \, \ub) \, | \,u_0 \leq u \leq 0, \,\,  0\leq \ub \leq \ub^\ast \}.
\eeq
The initial data is given on $\Cb_0$ and $C_{u_0}$. We will abbreviate \eqref{def-Dext} (in particular $\D_{\tExt} (u_0; \de)$) as $\D_{\tExt}$ when there is no room for confusion.

Since we are considering a small neighbourhood of the tip $\ub=u=0$, we may assume $|\ub|$, $|u|$ are both small in $\D_{\tExt}$,
\beq\label{small-u-ub}
|\ub|, \, |u| \leq \de \quad \text{in} \,\, \D_{\tExt},
\eeq
where $\de$ is a small constant. In particular, we take  \[ |u_0| = \de. \]

We shall recall \eqref{def-A0} for the definitions of $\al_0$, $\tal \dots$

We propose the following Data Assumption 1, which is natural from the perspective of weighted energy.
\begin{assumption}[Data Assumption 1]\label{Ass-data1}
Let 
\beq\label{def-ld-s-s1-ext} 
0 <  \ld \leq \frac{1}{2}, \quad  0<s_1 < \frac{\sqrt{89}-9}{8}\approx0.0542, \quad  s_1<s < \ld. 
\eeq	

On the past null cone $\Cb_0$, we assume that 
\beq\label{ass-data-Cb0-1} 
\al_0^2  + \Ph_0^2 + \mu_0 < |u|^{2s}, \quad \text{on} \,\, \Cb_0,
\eeq
 and
\beq\label{ass-data-Cb0-2} 
\int_{\Cb_0} h^{-1} \(\frac{ \Ph^2 }{ r^{1+2s_1} } +  \frac{h^2(\p_u w)^2}{r^{1+2s_1}} \)  \di u \lesssim \de^{2(s-s_1)}. 
\eeq  

We assume on the initial outgoing cone $C_{u_0}$ that 
\beq\label{ass-data-Cu0-E} 
\int_{C_{u_0} \cap \D_{\tExt}}  \Om^2 h \(\rho^{1-2 \ld}\frac{(\alp)^2}{r^{1+2s_1}} + \frac{\al^2 + \Ph^2  }{r^{1+2s_1} } \) \di \ub \lesssim \de^{2(s-s_1)}.  
\eeq
 
\end{assumption}

In connection with the H\"{o}lder class, we make Data Assumption 2 as follows.
\begin{assumption}[Data Assumption 2]\label{Ass-data2}
	We assume on the initial outgoing cone $C_{u_0}$ that
	\[ 
	r^{-s} \xi^{1-\ld}\alp|_{C_{u_0} \cap \D_{\tExt}}   \] is bounded.  
	
\end{assumption}	

By the gauge assumption \eqref{gauge-ub}, we have
\beq\label{gauge-Cu0}
\tO\big|_{C_{u_0} \cap \D_{\tExt} }=0. 
\eeq  
We also note that $|\Om^2_0 h_0 - 1/2 | \lesssim \de^{2s}$ and $|\hb_0 + 1/2| \lesssim \de^{2s}$.

\bg{remark}
The data induced from the interior solution in Theorem \ref{extension thm-Int} on $\Cb_0$ satisfy the data assumption \eqref{ass-data-Cb0-1}-\eqref{ass-data-Cb0-2}.  In particular,  the data of $r^{-s}\xi^{1-\ld} \alp\big|_{C_{u_0} \cap \D_{\tInt}}$ (Proposition \ref{lem-alp}) agrees with the data assumption \ref{Ass-data2}.
\ed{remark}

Before the statement of theorem, we note that 
\beq\label{def-xi-ext}
\xi=\frac{\ub}{|u|}, \quad \text{in} \,\, \D_{\tExt}.
\eeq
We also define 
\beq\label{def-be}
\be:=\p_u w.
\eeq

\begin{theorem}\label{thm-ext}
	Suppose the characteristic data satisfy Assumption \ref{Ass-data1}. There exists $\de>0$ (which is a small constant) such that we have a unique solution to the SSEYM extended to the domain $\D_{\tExt} (u_0; \de)$  enclosed by $C_{u_0}$, $\Cb_0$, $C_0$ and $\Cb_{\de}$.  
	
	In addition, separate the domain $\D_{\tExt} (u_0; \de)$ into two regions, \[ \R_I := \{ \xi  \leq v \} \cap \D_{\tExt}(u_0; \de), \quad  \R_{II} := \{ v \leq \xi \} \cap \D_{\tExt}(u_0; \de). \] Here we take $\de^{2s} \ll v^{1-2\ld} $ so that 
	\beq\label{def-ep}
	\ep^2:=v^{2\ld-1} \de^{2s}
	\eeq is a small constant. The following pointwise estimates hold,
\alis{
|\tPh| + |\tbe|  \lesssim \xi r^{s},\quad  |\tmu| \lesssim \xi r^{2s},  \quad |\tal| \lesssim \xi^{\ld} r^{s},  \quad \text{in} \,\, \R_I,\\
\al^2 + \Ph^2 + \mu \leq \ep^2, \quad \text{in} \,\, \R_{II}.
}	
Moreover, the following energy estimates hold,
\alis{
	& \int_{C_u}   \xi^{1-2 \ld} \frac{(\alp)^2}{r^{1+2s_1}} \Om^2 h \di \ub  \lesssim \de^{2(s-s_1)}, \quad \text{in} \,\, \R_{I} \nnb \\
	& \int_{C_u} \frac{\al^2 + \Ph^2  }{r^{1+2s_1} }  \Om^2 h\di \ub \\
	&\qquad  + \int_{\Cub}  \frac{ \Ph^2 + h^2(\p_u w)^2 }{ r^{1+2s_1} }   h^{-1}  \di u \lesssim   \de^{2(s-s_1)}, \quad \text{in} \,\, \R_{I}, \\
	& \int_{C_u} \frac{(\alp)^2 + \al^2 + \Ph^2  }{r^{1+2s_1} } \Om^2 h\di \ub \nnb \\
	& \qquad + \int_{\Cub}  \frac {\al^2 + \Ph^2 + h^2 (\p_u w)^2}{r^{1+2s_1}} h^{-1}  \di u \lesssim \ep^2 \de^{-2s_1}, \quad \text{in} \,\, \R_{II}.
}

If in addition, the data satisfy Assumption \ref{Ass-data2}, then the following pointwise estimates hold,
\alis{
|\alp| \lesssim \xi^{\ld-1} r^{s}, \quad \text{in} \,\, \R_I,\\
  |\alp| \lesssim \ep v^{-1/2}, \quad \text{in} \,\, \R_{II}.
}	 
\end{theorem}

In what follows, we will prove Theorem \ref{thm-ext}.

\subsection{Region I} 
We define Region I as \[ \R_I := \{ \xi  \leq v \} \cap \D_{\tExt},   \] 
where $v$ is a small constant.

\begin{lemma}\label{lem-R1-int-0}
	Suppose we have data satisfying Assumption \ref{Ass-data1}.
	Then in $\R_I$, \[r \sim |u|, \] and the following estimates hold,
	\alis{
		& |\tal| \lesssim \xi^{\ld} r^{s},\\
		&|\tPh|  + |\tbe|  \lesssim \xi r^{s}, \\
		&  |\tmu|+| \tih | +| \thb | \lesssim \xi r^{2s},\\
		&  \Big|  \frac{\tO}{\Om^2_0 h_0} \Big| \lesssim  \xi.
	}
	
In particular, we have on the initial outgoing cone $C_{u_0}$ that
	\[ |u|^{-s} \xi^{-\ld } \tal|_{C_{u_0} \cap \R_I}   \] is bounded.  
	
\end{lemma}
We will prove this lemma in the following subsections.

\subsubsection{Bootstrap assumptions}
We begin with the bootstrap assumptions. Assume that there is a large constant $\Ld$, such that in $\R_I$, 
\ali{BT-YM0}{
	& \Big| \Om^2 h - \frac{1}{2} \Big| + |\tih| + |\thb|  \leq \frac{1}{4}, \nnb \\
	& | \al |^2, |\Ph|^2, \mu  \leq  \Ld^2 r^{2s}.
}

\subsubsection{Estimates for $r$}
Integrating the equation $\p_{\ub} r = \Om^2 h $ in $\ub$, we have \[ \frac{1}{4}  |u| \leq \frac{1}{4} (\ub + |u| ) \leq r  \leq \frac{3}{4} ( \ub + |u| ), \quad \text{in} \,\, \R_I. \] Since $\R_I$, $\ub \leq v |u|$. Thus we have $r \lesssim |u|$ and hence 
\beq\label{equi-r-u-R1} 
r \sim |u| \quad \text{in}\,\, \R_I. 
\eeq 
We will use this equivalence in the following estimates without pointing out. In particular, the equivalence \eqref{equi-r-u-R1} implies \[ \xi \sim \rho \quad \text{in} \,\, \R_I, \] where 
\[\rho = \frac{\ub}{r} \quad  \text{in} \,\, \D_{\tExt}. \] 

Note that $\tir = r- r_0$. From $\p_{\ub} \tir = \Om^2 h \geq 0$, we know that $\tir \geq0$ and \[ \p_{\ub} \ftr + \frac{\tir}{r^2} \Om^2 h= \frac{\Om^2 h}{r}. \] Integrating in $\ub$ and using the bootstrap assumptions \eqref{E:BT-YM0} and the equivalence \eqref{equi-r-u-R1}, we obtain
\[ \ftr + \int_{0}^{\ub} \frac{\tir}{r^2} \Om^2 h \di \ub = \int_{0}^{\ub} \frac{\Om^2 h}{r} \di \ub \lesssim \frac{\ub}{|u|}. \]
That is, we have 
\beq\label{improve-R10-r}  \ftr  \lesssim \xi   \leq v. 
\eeq

As a consequence of the bootstrap assumptions \eqref{E:BT-YM0}, the data assumption \eqref{ass-data-Cb0-1} and the equivalence \eqref{equi-r-u-R1}, we have 
\ali{pre-al-Ph-R1-0}{
	& \al^2 + \Ph^2 + \frac{\mu}{1-\mu} \lesssim  \Ld^2 |u|^{2s}.
}

\subsubsection{Estimates for $|\tih|, \, |\thb|$ and $ |\Ph|, \, |\mu|$}
We recall \eqref{E:eq-tilde} for the equations of $\p_{\ub} \mu$, $\p_{\ub} \Ph$, $\p_{\ub} \ln \frac{h}{h_0}$ and $\p_{\ub} \ln \frac{\hb}{\hb_0}$, together with
\alis{
\p_{\ub} \be ={}& - \frac{\Om^2 h}{r} w h^{-1} \Ph, \\ 
	\p_{\ub} \tilde{w} ={}& \Om^2 h \al.
}
As a result of the bootstrap assumptions \eqref{E:BT-YM0} and \eqref{E:pre-al-Ph-R1-0}, we have
\alis{
	& |\p_{\ub} \tmu|, \, \big| \p_{\ub} \ln \frac{h}{h_0} \big|, \, \big|\p_{\ub} \ln \frac{\hb}{\hb_0} \big|  \\
	 \lesssim {}&  \(  \mu + \al^2 + \Ph^2  \)\frac{\Om^2 h }{r} \lesssim \Ld^2 \frac{|u|^{2s}}{|u|}, \\
	& |\p_{\ub}\tPh| + |\p_{\ub} \tbe| \lesssim \(   |\al| + |\Ph|   \) \frac{1}{|u|} \lesssim  \Ld \frac{|u|^{s}}{|u|}, \\
	& |\p_{\ub} \tilde{w}| \lesssim |\al|  \lesssim  \Ld |u|^{s}.
}
Thus an integration yields
\begin{align}
	& | \tilde{w}|  \lesssim   \Ld  |u|^{1+ s} \xi, \nnb \\
	& |\tPh |+|\tbe | \lesssim    \Ld  |u|^{s} \xi,\nnb \\
	& |\tmu |, \, \big| \ln \frac{h}{h_0} \big|,  \,\big|  \ln \frac{\hb}{\hb_0} \big|  \lesssim \Ld^2 |u|^{2s} \xi, \label{improve-R10-YM0}
\end{align}
which further implies that
\beq\label{improve-R100-YM0}
\big| \frac{\tih}{h_0} \big| + \big| \frac{\thb}{\hb_0} \big| \lesssim   \Ld^2 |u|^{2s} \xi. 
\eeq
In summary, since $\xi \leq v$ and $v$ is small enough, and by the data assumption \eqref{ass-data-Cb0-1}, we have proved
\beq\label{improve-R11-YM0}
|\Ph|^2,  \,\mu  \leq \frac{1}{2} \Ld^2 r^{2s} \quad \text{and} \quad | \tih |,  \, | \thb |  \lesssim v \Ld^2 r^{2s}, \quad \text{in}\,\, \R_I. 
\eeq

\subsubsection{Estimate for $\tO$}
The equation \eqref{eq-L-Omh}, 
leads to
\alis{
	\p_u \( \ln \( \frac{\Om^2 h}{\Om^2_0 h_0} \) \) ={}& - h^{-1} \frac{\mu}{r} +  h_0^{-1} \frac{\mu_0}{r_0} + h^{-1} \frac{\Ph^2}{r} - h_0^{-1} \frac{\Ph_0^2}{r_0}.
}
Using the above estimates \eqref{improve-R10-r}-\eqref{improve-R100-YM0},  
\alis{
	\Big| \p_u \( \ln \( \frac{\Om^2 h}{\Om^2_0 h_0} \) \) \Big| \lesssim {}& 
	\Ld^2 \frac{ \xi |u|^{2s}}{|u|} = \Ld^2 \frac{\ub |u|^{2s}}{|u|^{2}}.
}
We then have
\[
\Big| \ln \( \frac{\Om^2 h}{\Om^2_0 h_0} \) \Big| \lesssim   \Ld^2\frac{ \ub |u|^{2s}}{|u|} =   \Ld^2 \xi |u|^{2s}.
\]  
That is, we proved 
\beq\label{improve-R1tO-YM}
\Big|  \frac{\tO}{\Om^2_0 h_0} \Big| \lesssim  \Ld^2 v.
\eeq

\subsubsection{Estimate for $\tal$}\label{sec-tal-ext-1}
For the second part of Lemma \ref{lem-R1-int-0}, we first provide an estimate for the data $|\tal (u_0, \ub)|$. Note that 
\alis{
	&|\tal (u_0, \ub)|^2 =   \( \int_{0}^{\ub} \Om^2 h r^{-1} \alp \di \ub^\prime \)^2\\
	\lesssim{}&  \int_{0}^{\ub} \Om^2 h r^{-1-2s_1} \rho^{1-2\ld} (\alp)^2  \di \ub^\prime \cdot \int_{0}^{\ub} \Om^2 h r^{-1+2s_1} \rho^{2\ld-1}    \di \ub^\prime,
}
which gives, by the data assumption \ref{Ass-data1} and the equivalence \eqref{equi-r-u-R1}, 
\beq\label{ini-tal}
|\tal (u_0, \ub)|^2  	\lesssim   |u_0|^{2s -2s_1}\cdot |u_0|^{2s_1} \xi^{2\ld} =  |u_0|^{2s} \xi^{2\ld}.
\eeq

Using the equation for $\tal$ \eqref{E:eq-tal} and the estimates in \eqref{improve-R10-YM0}-\eqref{improve-R100-YM0}, we obtain, in $\R_I$
\alis{
	\p_u \tal 
	= {} & h^{-1} \frac{\mu - \Ph^2}{r} \tal + \tX,  \quad \text{with} \,\,  |\tX| \lesssim  \Ld \frac{ \xi |u|^{s}}{|u|}.
}  
Analogous to the proof leading to Proposition \ref{pro-tal-Int}, we have by \eqref{ini-tal}
\[ r^{-2s} \rho^{-2\ld} \tal^2 + \int_{u_0}^u \rho^{-2 \ld} (-\hb) \frac{ \tal^2}{r^{1+2s}} \di u^\prime \lesssim I_0 + \Ld^2 \xi^{2(1-\ld)}. \] 
It follows that
\beq\label{esti-tal-R1-ld} 
|\tal|^2 \lesssim  \(I_0+ v^{2-2\ld} \Ld^2 \)  \rho^{2\ld} r^{2s}, \quad \text{in} \,\, \R_I. 
\eeq
Since in $\R_I$, $\rho \sim \xi \lesssim v$ is small enough, the estimate \eqref{esti-tal-R1-ld} implies
\beq\label{improve-R1tal-YM}
|\tal|^2  \lesssim \xi^{2\ld} r^{2s}, \quad \text{in} \,\, \R_I. 
\eeq
By Data Assumption \ref{Ass-data1}, we have
\beq\label{improve-R1tal-YM0}
|\al|^2  \leq  \frac{1}{2} \Ld^2 r^{2s}, \quad \text{in} \,\, \R_I. 
\eeq

In view of  \eqref{improve-R11-YM0}, \eqref{improve-R1tO-YM} and \eqref{improve-R1tal-YM0}, by virtue of the smallness of $v$,  
 we have closed the bootstrap argument in Region I and hence  Lemma \ref{lem-R1-int-0} is proved.

\subsubsection{Energy estimates in Region I}
Based on the pointwise estimates derived previously, we establish an energy bound (in particular, the second order energy) in Region I, which will be useful for the estimates in Region II. Define the truncated region \[\R_I(u_1) :=\R_I \cap \{ u \in [u_0,\, u_1]\}, \] with $u_0 \leq u_1 <0$.
Denote the spacelike boundaries  
\beq\label{def-B1} 
B_1 := \{ \xi = v \} \cap \D_{\tExt}. 
\eeq 

\bg{lemma}\label{lem-energy-RI}
Suppose we have data satisfying Assumption \ref{Ass-data1}. Then in $\R_I(u_1)$, we have the folowing estimates 
\alis{
	&\int_{C_{u_1}} \Om^2 h \( \frac{\al^2}{r^{1+2s_1} } +  \frac{ \Ph^2 }{ r^{1+2s_1} }\)  \di \ub \\
	& + \int_{u_0}^{u_1} h^{-1} \(\frac{ \Ph^2 }{ r^{1+2s_1}  } +  \frac{h^2(\p_u w)^2}{ r^{1+2s_1} } \)\Big|_{B_1} \di u \nnb \\
	& + \int_{u_0}^{u_1} v \Om^2 h \( \frac{\al^2}{r^{1+2s_1}  } +  \frac{ \Ph^2 }{ r^{1+2s_1} }\) \Big|_{B_1} \di u \nnb\\
	&+ \iint_{\R_I(u_1)}  \(  \frac{ \Ph^2 }{r^{2+2s_1}}  +  \frac{ \al^2 }{r^{2+2s_1}} +   \frac{h^2(\p_u w)^2}{ r^{2+2s_1}} \) \Om^2 \di \ub \di u \nnb \\
	\lesssim {}& \de^{2(s-s_1)},
} 
and
\alis{
	& \int_{C_{u_1}} \Om^2 h \rho^{1-2 \ld} \frac{ (\alp)^2}{r^{1+2s_1} }  \di \ub + \int_{u_0}^{u_1} v \Om^2 h \rho^{1-2 \ld} \frac{ (\alp)^2}{r^{1+2s_1} }  \Big|_{B_1} \di u \nnb\\
	& + \iint_{\R_I(u_1)}  \rho^{1-2 \ld} \(1-\mu \) \frac{(\alp)^2}{r^{2+2s_1}}  \Om^2 \di u \di \ub \\
	& + \iint_{\R_I(u_1)} \(1+(1-2\ld)\rho^{-1}\) \rho^{1-2 \ld}   h^{-1} \frac{\al^2 + \Ph^2 + h^2(\p_u w)^2}{r^{2+2s_1}} \di u \di \ub \nnb\\
	\lesssim{}& \de^{2(s-s_1)}.
} In particular,
\[\int_{u_0}^{u_1} v \Om^2 h   \frac{ (\alp)^2}{r^{1+2s_1} }   \Big|_{B_1} \di u \lesssim v^{2\ld -1} \de^{2(s-s_1)}.\]

\ed{lemma}

\bpf
It suffices to focus on the case $0<  \ld < 1/2$, since when $\ld = 1/2$, this lemma follows by applying the unweighted energy estimates from \cite[Section 3.5]{Li-Wang-extension1} on the domain $\R_I(u_1)$. 

Applying the identity $\eqref{E:eid-E-1} + \frac{1}{2} \eqref{E:eid-Eb-1}$ with $b=2s_1$ on the domain $\R_I (u_1)$, we have the following energy inequality
\alis{
	&\int_{C_{u_1}} \Om^2 h \( \frac{\al^2}{r^{1+2 s_1}} +  \frac{ \Ph^2 }{ 4 r^{1+2 s_1}}\)  \di \ub + \int_{u_0}^{u_1} h^{-1} \(\frac{ \Ph^2 }{2 r^{1+2 s_1} } +  \frac{h^2(\p_u w)^2}{2 r^{1+2 s_1}} \)\Big|_{B_1} \di u \nnb \\
	& + \int_{u_0}^{u_1} v \Om^2 h \( \frac{\al^2}{r^{1+2 s_1} } +  \frac{ \Ph^2 }{ 4 r^{1+2 s_1}}\) \Big|_{B_1} \di u \\ 
	&+ \int_{u_0}^{u_1} \int_{0}^{v |u|} \frac{3+2 s_1}{4}  \frac{ \Ph^2 }{r^{2+2 s_1}}  \Om^2 \di \ub \di u  +  \int_{u_0}^{u_1} \int_{0}^{v |u|}  \mu \Om^2 \frac{ \Ph^2 }{r^{2}} \di \ub \di u\nnb \\
	&+ \int_{u_0}^{u_1} \int_{0}^{v |u|} \( 1+2 s_1 + 2  \al^2  \) \Om^2 \frac{h^2(\p_u w)^2}{2 r^{2+2 s_1}} \di \ub \di u \nnb \\
	\lesssim {}& \int_{C_{u_0}} \Om^2 h \(\frac{\al^2}{r^{1+2s_1} } + \frac{ \Ph^2 }{4 r^{1+2 s_1}}\) \di \ub + \int_{\Cb_0} h^{-1} \(\frac{ \Ph^2 }{2 r^{1+2 s_1} } +  \frac{h^2(\p_u w)^2}{2 r^{1+2 s_1}} \)  \di u \\
	& + \int_{u_0}^{u_1} \int_{0}^{v |u|}   \( \( 1+2 s_1\) \frac{\al^2}{r^{2+2 s_1}} +  \Ph^2 \frac{ \Ph^2 }{4 r^{2+2 s_1}} \)\Om^2 \di \ub \di u.
} 
By virtue of Data Assumption \ref{Ass-data1},  \[\int_{\Cb_0} h^{-1} \(\frac{ \Ph^2 }{2 r^{1+2s_1} } +  \frac{h^2(\p_u w)^2}{2 r^{1+2s_1}} \)  \di u \lesssim \de^{2(s-s_1)}, \] 
and
 \[	\int_{C_{u_0}} \Om^2 h \(\frac{\al^2}{r^{1+2s_1} } + \frac{ \Ph^2 }{4 r^{1+2s_1}}\) \di \ub  
  \lesssim \de^{2(s-s_1)}.\] 
Note that in $\R_I$, $r \sim |u|$ \eqref{equi-r-u-R1}, the estimates in Lemma \ref{lem-R1-int-0} helps to bound the bulk terms on the right hand side,
\alis{
&	\int_{u_0}^{u_1} \int_{0}^{v |u|}   \(\frac{\al^2}{r^{2+2s_1}} +  \Ph^2 \frac{ \Ph^2 }{ 4r^{2+2s_1}}\) \Om^2 \di \ub \di u\\
\sim & \int_{u_0}^{u_1} \int_{0}^{v |u|}  \( \frac{\al^2}{|u|^{2+2s_1}}  +    \Ph^2  \frac{ \Ph^2 }{|u|^{2+2s_1}}\) \Om^2 \di \ub \di u	\\
\lesssim & \int_{u_0}^{u_1} \frac{  v |u|^{2s}}{|u|^{1+2s_1} }   \di u \lesssim   \frac{v}{s-s_1} |u_0|^{2(s-s_1)} \lesssim v \de^{2(s-s_1)}.
}
Putting all these together, we have 
\ali{eid-sub-R1}{
	&\int_{C_u} \Om^2 h \( \frac{\al^2}{r^{1+2s_1} } +  \frac{ \Ph^2 }{ 4 r^{1+2s_1} }\)  \di \ub + \int_{u_0}^{u_1} h^{-1} \(\frac{ \Ph^2 }{2 r^{1+2s_1}  } +  \frac{h^2(\p_u w)^2}{2 r^{1+2s_1} } \)\Big|_{B_1} \di u \nnb \\
    & + \int_{u_0}^{u_1} v \Om^2 h \( \frac{\al^2}{r^{1+2s_1}  } +  \frac{ \Ph^2 }{ 4 r^{1+2s_1} }\) \Big|_{B_1} \di u \nnb\\
    &+ \iint_{\R_I(u_1)}  \(  \frac{ \Ph^2 }{r^{2+2s_1}}  +  \frac{ \al^2 }{r^{2+2s_1}} + \( 1 + 2  \al^2  \) \frac{h^2(\p_u w)^2}{2 r^{2+2s_1}} \) \Om^2 \di \ub \di u \nnb \\
	\lesssim {}& \de^{2(s-s_1)}.
}
 
Next, we pass to the second-order energy. Using the second order equation \eqref{eq-pu-alp}, we derive
\alis{
& \p_u \( \Om^2 h r^{-1-2s_1} (\alp)^2 \) - \p_u (\Om^2 h )  r^{-1-2s_1}(\alp)^2 \\
& \quad- \p_u r^{-1-2s_1} \Om^2 h (\alp)^2 - 2 r^{-2-2s_1} \hb (\alp)^2 \Om^2 h  \\
={}&  \frac {4\Om^2}{r^{2+2s_1}}  \( \mu - \Ph^2 \) (\alp)^2 +  2 \alp \frac{ \Om^2}{r^{2+2s_1}} \cdot X, 
}
 with 
\alis{ X ={}&  2 w  \Ph  - 2  w^2 \al  \\
	&-  r \Ph \al  - 6 w \Ph \al^2 + 2 \(2 \Ph^2 - \mu \) \al + 2 \(1  - \Ph^2 \)   \al^3, 
} and we know by Lemma \ref{lem-R1-int-0} that \[ |X| \lesssim |u|^{s}. \]
Multiplying $\rho^{1-2 \ld}$ which is equivalent to $\xi^{1-2\ld}$ in $\R_I$ and adding three terms on both side of the above equation
\alis{
&- \p_{\ub} \(  \rho^{1-2\ld} h^{-1} r^{-1-2s_1} \Ph^2 \) \\
&- \p_{\ub} \( \rho^{1-2\ld} h^{-1} r^{-1-2s_1} \al^2 \) \\
&- \p_{\ub} \( \rho^{1-2\ld} h r^{-1-2s_1} (\p_u w)^2 \), 
}
which will give spacetime integrals with favourable signs. Namely,
\alis{
& \p_u \( \rho^{1-2 \ld} \Om^2 h r^{-1-2s_1} (\alp)^2 \) - \p_u \(\rho^{1-2 \ld}\) \Om^2 h r^{-1-2s_1} (\alp)^2 \\
&\qquad + (1-2s_1)\rho^{1-2 \ld} \(1-\mu\) r^{-2-2s_1} (\alp)^2 \Om^2 \\
&- \p_{\ub} \(  \rho^{1-2\ld} h^{-1} r^{-1-2s_1} \Ph^2 \) + \p_{\ub} \(  \rho^{1-2\ld}\) h^{-1} r^{-1-2s_1} \Ph^2 \\
&- \p_{\ub} \( \rho^{1-2\ld} h^{-1} r^{-1-2s_1} \al^2 \) + \p_{\ub} \( \rho^{1-2\ld}\) h^{-1} r^{-1-2s_1} \al^2  \\
&- \p_{\ub} \( \rho^{1-2\ld} h r^{-1-2s_1} (\p_u w)^2 \) + \p_{\ub} \( \rho^{1-2\ld}\) h r^{-1-2s_1} (\p_u w)^2  \\
& + 2 \rho^{1-2 \ld} r^{-2-2s_1} \al^2 \Ph^2 \Om^2 + 2 \rho^{1-2 \ld} r^{-2-2s_1} \Om^2 \al^4  \\
 ={}& \rho^{1-2 \ld} r^{-2-2s_1} \Om^2 \( \( 3 + 2 s_1\) \Ph^2 -  4 w \Ph \al + \(1+2s_1\) \al^2 - 2 \al  \alp\) \\
  & + \rho^{1-2 \ld} r^{-2-2s_1} \Om^2 \(    2 w h \p_u w \Ph +  \( 1 + 2 s_1 + 2 \al^2 \) h^2 (\p_u w)^2 \) \\
 & + \rho^{1-2 \ld} r^{-2-2s_1} \Om^2 \(  3  \( \mu - \Ph^2 \) (\alp)^2 +  2 \alp  \cdot X\).
}
Since $\p_u \rho =- \rho r^{-1} \hb$, $\p_{\ub} \rho = r^{-1} \( 1- \rho \Om^2 h\)$, we have
\alis{
	& \p_u \( \rho^{1-2 \ld} \Om^2 h r^{-1-2s_1} (\alp)^2 \) + 2 \(\ld - s_1\) \rho^{1-2 \ld} \( 1-\mu\) \Om^2 r^{-2-2s_1} (\alp)^2  \\
&- \p_{\ub} \(  \rho^{1-2\ld} h^{-1} r^{-1-2s_1} \Ph^2 \) +  \( 1-2 \ld \) \rho^{-2 \ld} \( 1- \rho \Om^2 h\)  h^{-1} r^{-2-2s_1} \Ph^2   \\
&- \p_{\ub} \( \rho^{1-2\ld} h^{-1} r^{-1-2s_1} \al^2 \) + \( 1-2 \ld \) \rho^{-2 \ld} \( 1- \rho \Om^2 h\) h^{-1} r^{-2-2s_1} \al^2  \\
&- \p_{\ub} \( \rho^{1-2\ld} h r^{-1-2s_1} (\p_u w)^2 \) + \( 1-2 \ld \) \rho^{-2 \ld} \( 1- \rho \Om^2 h\) h r^{-2-2s_1} (\p_u w)^2  \\
& + 2 \rho^{1-2 \ld} r^{-2-2s_1} \al^2 \Ph^2 \Om^2 + 2 \rho^{1-2 \ld} r^{-2-2s_1} \Om^2 \al^4  \\
={}& \rho^{1-2 \ld} r^{-2-2s_1} \Om^2 \( \( 3 + 2 s_1\) \Ph^2 -  4 w \Ph \al + \(1+2s_1\) \al^2 - 2 \al  \alp\) \\
& + \rho^{1-2 \ld} r^{-2-2s_1} \Om^2 \(    2 w h \p_u w \Ph +  \( 1 + 2 s_1 + 2 \al^2 \) h^2 (\p_u w)^2 \)\\
& + \rho^{1-2 \ld} r^{-2-2s_1} \Om^2 \(  3  \( \mu - \Ph^2 \) (\alp)^2 +  2 \alp  \cdot X\).
}Using the Cauchy--Schwarz inequality and absorbing coefficients of $\iint\frac{1}{r^{2+2s_1}} (\alp)^2$ by the left-hand side, we achieve
\alis{
	& \int_{C_{u_1}} \( \rho^{1-2 \ld} \Om^2 h r^{-1-2s_1} (\alp)^2 \) \di \ub + \int_{u_0}^{u_1} v  \rho^{1-2 \ld} \Om^2 h r^{-1-2s_1} (\alp)^2 \Big|_{B_1} \di u \\
	& + \iint_{\R_I(u_1)} 2 \(\ld - s_1\) \rho^{1-2 \ld} (1-\mu)  r^{-2-2s_1}  (\alp)^2 \Om^2 \di u \di \ub \\
	&+  \iint_{\R_I(u_1)}  \( 1-2 \ld \) \rho^{-2 \ld}  h^{-1} r^{-2-2s_1} \(\Ph^2 + \al^2 + h^2 (\p_u w)^2 \)  \di u \di \ub \\
	\lesssim{}& \int_{C_{u_0}} \( \rho^{1-2 \ld} \Om^2 h r^{-1-2s_1} (\alp)^2 \) \di \ub \\
	&+ \int_{\Cb_0} \rho^{1-2\ld} r^{-1-2s_1} \( h^{-1} \Ph^2 +  h^{-1} \al^2 + h (\p_u w)^2 \) \di u \\
	&+\int^{u_1}_{u_0} \rho^{1-2\ld} r^{-1-2s_1} \( h^{-1} \Ph^2 +  h^{-1} \al^2 + h (\p_u w)^2 \) \Big|_{B_1} \di u \\
	&+\iint_{\R_I(u_1)} \rho^{1-2\ld} r^{-2-2s_1} \(  \al^2 + \Ph^2 + h^2(\p_u w)^2 \) \Om^2 \di u \di \ub.
}
Note that \[ \rho \sim \xi \leq v, \quad \text{in} \,\, \R_I \] is small, and hence the spacetime integrals on the right-hand side can be absorbed by the left-hand side. As a remark, we use the fact $\ld < 1/2$ here. We thus have
\alis{
& \int_{C_{u_1}} \( \rho^{1-2 \ld} \Om^2 h r^{-1-2s_1} (\alp)^2 \) + \int_{u_0}^{u_1} v  \rho^{1-2 \ld} \Om^2 h r^{-1-2s_1} (\alp)^2 \Big|_{B_1} \di u \\
& + \iint_{\R_I(u_1)}  2 \(\ld - s_1\) \rho^{1-2 \ld} \( 1-\mu\) r^{-2-2s_1} (\alp)^2 \Om^2 \di u \di \ub  \\
&+  \iint_{\R_I(u_1)} (1-2\ld)  \rho^{-2 \ld}   h^{-1} r^{-2-2s_1} \(\Ph^2 + \al^2 + h^2 (\p_u w)^2 \) \di u \di \ub  \\
\lesssim{}& \int_{C_{u_0}} \( \rho^{1-2 \ld} \Om^2 h r^{-1-2s_1} (\alp)^2 \) \di \ub \\
& + \int_{\Cb_0} \rho^{1-2\ld} r^{-1-2s_1} \( h^{-1} \Ph^2 +  h^{-1} \al^2 + h (\p_u w)^2 \)\di u \\
&+\int_{u_0}^{u_1} \rho^{1-2\ld} r^{-1-2s_1} \( h^{-1} \Ph^2 +  h^{-1} \al^2 + h (\p_u w)^2 \)\big|_{B_1} \di u.
}
In addition, $r \sim |u|$ in $\R_1$, by the pointwise estimates in the preceding sections applied on $B_1$,
\alis{
&  \int^{u_1}_{u_0} \rho^{1-2\ld} r^{-1-2s_1} \( h^{-1} \Ph^2 +  h^{-1} \al^2 + h (\p_u w)^2 \)\big|_{B_1} \di u \\
\lesssim {}&  \frac{v^{1-2\ld}}{s-s_1} |u_0|^{2(s-s_1)} \lesssim v^{1-2\ld} \de^{2(s-s_1)}.
}
Then by Data Assumption \ref{Ass-data1},
\alis{
& \int_{C_{u_1}} \( \rho^{1-2 \ld} \Om^2 h r^{-1-2s_1} (\alp)^2 \) + \int_{u_0}^{u_1} v  \rho^{1-2 \ld} \Om^2 h r^{-1-2s_1} (\alp)^2 \Big|_{B_1} \di u \\
& + \iint_{\R_I(u_1)}  2 \(\ld - s_1\) \rho^{1-2 \ld} \( 1-\mu\) r^{-2-2s_1} (\alp)^2 \Om^2 \di u \di \ub  \\
&+  \iint_{\R_I(u_1)} (1-2\ld)  \rho^{-2 \ld}   h^{-1} r^{-2-2s_1} \(\Ph^2 + \al^2 + h^2 (\p_u w)^2 \) \di u \di \ub  \\
\lesssim{}& \de^{2(s-s_1)}.
}
Combining with \eqref{E:eid-sub-R1}, we have
\ali{est-alp-R1}{
& \int_{C_{u_1}} \Om^2 h r^{-1-2s_1} \( \rho^{1-2 \ld} (\alp)^2 + \al^2 + \Ph^2\) \nnb \\
& + \int_{u_0}^{u_1} h^{-1} r^{-1-2s_1} \( \Ph^2 + h^2(\p_u w)^2 \)\Big|_{B_1} \di u \nnb \\
& + \int_{u_0}^{u_1} v \Om^2 h r^{-1-2s_1} \( \rho^{1-2 \ld} (\alp)^2 + \al^2 + \Ph^2 \) \Big|_{B_1} \di u \nnb\\
& + \iint_{\R_I(u_1)}  2 \ld \rho^{1-2 \ld} \( 1-\mu\) r^{-2-2s_1} (\alp)^2 \Om^2 \di u \di \ub \nnb \\
&+  \iint_{\R_I(u_1)}\( \Om^2 h +(1-2\ld) \rho^{-2\ld} \)   h^{-1} \frac{\Ph^2 + \al^2 + h^2 (\p_u w)^2}{ r^{2+2s_1}}  \di u \di \ub \nnb \\
\lesssim{}& \de^{2(s-s_1)}.
}
In particular, \eqref{E:est-alp-R1} implies that
\beq\label{est-alp1-R1}
 \int_{u_0}^{u_1} v \Om^2 h   \frac{ (\alp)^2}{r^{1+2s_1} }   \Big|_{B_1} \di u \lesssim v^{2\ld-1}\de^{2(s-s_1)}.
\eeq

\epf

We remark that all the previous results are obtained under Data Assumption \ref{Ass-data1}. If, in addition, the data satisfy Assumption \ref{Ass-data2} (i.e., belong to the H\"{o}lder class), we will show that the solution remains in the same H\"{o}lder class throughout Region I.

\begin{lemma}\label{lem-R1-int}
	Suppose we have data satisfying Assumption \ref{Ass-data1}-\ref{Ass-data2}.
	Then the following estimates hold,
	  \[|\alp| \lesssim \xi^{\ld-1} r^{s},\quad \text{in} \,\, \R_I.\]
\end{lemma}

\bpf  
By the equation of $\alp$ \eqref{eq-pu-alp},  we have,
\beq\label{tran-alp2-YM}
\p_u (\alp)^2 - \frac{2\hb}{r} (\alp)^2  - \frac {4h^{-1}}{r}  \( \mu - \Ph^2 \) (\alp)^2 =   2 \alp \frac{ h^{-1}}{r} \cdot X, 
\eeq where 
\alis{ X ={}&  2 w  \Ph  - 2  w^2 \al  \\
	&-  r \Ph \al  - 6 w \Ph \al^2 + 2 \(2 \Ph^2 - \mu \) \al + 2 \(1  - \Ph^2 \)   \al^3, 
} and we know from the data assumption \eqref{ass-data-Cb0-1} and Lemma \ref{lem-R1-int-0} that \[ |X| \lesssim |u|^{s}. \]
Multiplying $\rho^{2-2\ld} r^{-2s}$ on \eqref{tran-alp2-YM}, we obtain
\alis{
	& \p_u \( r^{-2s} \rho^{2-2\ld} (\alp)^2 \) +  2\( 1 - (1-\ld) - s  + 2\frac{\Ph^2 - \mu}{1-\mu} \) \rho^{2-2\ld} (- \hb) \frac{(\alp)^2}{r^{1+2s}}    \\
	={}& 2 r^{-2s} \rho^{2-2\ld} \alp  \frac{ h^{-1}}{r} \cdot X.
}
We have chosen the parameters satisfying \[1 - (1-\ld) - s  =\ld - s >0. \] Following the argument in the $\tal$ case (subsection \ref{sec-tal-ext-1}), we conclude 
\beq\label{pt-alp-R1-YM} 
|\alp|^2 \lesssim r^{2s} \rho^{2\ld - 2}, \quad \text{in} \,\, \R_I. 
\eeq

Since in $\R_I$, $\rho \sim \xi$, this Lemma is proved.

\epf

\subsection{Region II} 
We define the far-away exterior region, denoted by Region II, to be
\beq\label{def-R2-int}
 \R_{II} := \{ v \leq \xi \} \cap \D_{\tExt},
 \eeq where $v$ is the small constant used in Region I.  More explicitly, Region II is described as \[ \R_{II} = \left\lbrace \(u, \ub \) \big|  u \in [u_0, 0), \,\, \ub \in [v |u|, \ub^\ast ] \right\rbrace . \]
In this section, we will establish energy estimates in Region II; these will further yield pointwise estimates.

 Denote the value of a variable $X$ on the spatial boundary $B_1$ \eqref{def-B1}  by $X_1$.
Recall that, $\ep^2$ and $\de$ are small constants defined in \eqref{def-ep} and \eqref{small-u-ub}.
\begin{lemma}\label{lem-RII} 
	Suppose we have data satisfying Assumption \ref{Ass-data1}.	Then in $\R_{II}$,
	\alis{
		& \int_{C_u} \frac{ \Om^2 h }{r^{1+2s_1} } \( (\alp)^2 + \al^2 + \Ph^2 \) \di \ub \nnb \\
		& \qquad + \int_{\Cub}  \frac {\al^2 + \Ph^2 + h^2 (\p_u w)^2}{r^{1+2s_1}} h^{-1}  \di u \lesssim v^{2\ld-1} \de^{2(s-s_1)}, 
	}
	and 
\alis{
	 \mu + \Ph^2 + \al^2 \lesssim {} & v^{2\ld-1} \de^{2(s-s_1)} r^{2s_1} \leq \ep^2, \\
	 \big| \Om^2 h - \frac{1}{2} \big| \lesssim {} &   \ep^2, 
}	 where $\ep^2$ is a small constant given in \eqref{def-ep}.

If the data satisfy in addition Assumption \ref{Ass-data2}, we have
 \[ |\alp| \lesssim \de^{s-s_1} v^{\ld-1} r^{s_1} \leq \ep v^{-1/2}. \]  

\end{lemma}

In what follows, we will prove this lemma.

\subsubsection{Bootstrap assumptions}
We make the following bootstrap assumptions:
\ali{BT-R2-YM}{
	& \big| \Om^2 h - \frac{1}{2} \big| \leq \frac{1}{4},  \\
	& \mu + \Ph^2 + \al^2 \leq \ep^2 \Ld^2,
}  where $\Ld$ is a large constant.

As a consequence, we are able to give a quantitative estimate for $r$ in terms of $u$ and $\ub$. 

\subsubsection{Estimates for $r$}
Noticing that, along each $C_u$, we have
\alis{
 0 \leq	r - r|_{\Cb_0} ={}& \int^{\ub}_{0} \Om^2 h \di \ub^\prime \sim  \ub.	 
}
Combining with the fact $r|_{\Cb_0} \sim |u|$, we obtain in $\R_{II}$ the estimate for $r$,
\beq\label{est-r-R2-YM}
  r \sim  \ub +  |u|.  
\eeq
In view of  the definition of $\rho$ \eqref{def-rho}, the estimate \eqref{est-r-R2-YM} implies \[ \rho^{-1} \sim 1+ \xi^{-1} \lesssim v^{-1} \quad \text{in} \,\, \R_{II}. \]
Besides, in view of \eqref{small-u-ub}, we have \[ |\ub|, \, |u|, \, r \lesssim \de \quad \text{in} \,\, \R_{II}. \]

\subsubsection{Energy estimates}
The energy inequality \eqref{E:eid-sum2} with $b=2s_1$ and $\D=\R_{II}$  becomes,
\alis{
	&\int_{C_u} \frac{ \Om^2 h }{r^{1+2s_1} } \(  \al^2 + (\alp)^2 + \Ph^2 \) \di \ub \nnb\\
	& + \int_{\Cub}  \frac{h^{-1}}{r^{1+2s_1} } \(   \(   w \al - \Ph \)^2 +   \Ph^2  +  h^2 (\p_u w)^2 \)  \di u \nnb \\
	&+ \iint_{\D}    \frac{(\alp)^2 + \al^2 }{r^{2+2s_1}} \Om^2 \di u \di \ub + \iint_{\D}  \frac{\Ph^2 + h^2  (\p_u w)^2 }{r^{2+2s_1}} \Om^2 \di u \di \ub  \nnb \\
	\lesssim{}& \text{bdy} + \int_{C_{u_1}} \frac{ \Om^2 h }{r^{1+2s_1} } \(   \al^2 + (\alp)^2 + \Ph^2 \) \di \ub  \\
	& + \iint_{\D}  \( \al^2 + \mu + \Ph^2 + r|\Ph| + r | \al| \) \frac{\al^2 + (\alp)^2}{r^{2+2s_1}} \Om^2 \di u \di \ub,
}
where  bdy denotes the boundary terms given as below
\alis{
	\text{bdy} = & \int_{u_1}^u v  \frac{ \Om^2 h }{r^{1+2s_1} } \(   \al^2 + (\alp)^2 + \Ph^2 \) \Big|_{B_1} \di u^\prime \\
	& + \int_{u_1}^u  \frac{h^{-1}}{r^{1+2s_1} } \(   \(   w \al - \Ph \)^2 +  \Ph^2  +  h^2 (\p_u w)^2 \) \Big|_{B_1}\di u^\prime.
}Note that if $\ub > v \de$, $u_1 =u_0$, if $\ub < v \de$, the term $\int_{C_{u_1}}$ vanishes. Therefore, by Data Assumption \ref{Ass-data1}, 
\[	 \int_{C_{u_1}} \frac{ \Om^2 h }{r^{1+2s_1} } \(   \al^2 + (\alp)^2 + \Ph^2 \) \di \ub  
\lesssim  \frac{\de^{2(s-s_1)}}{v^{1-2\ld}}.\] 
Thanks to the energy estimate in Region I, Lemma \ref{lem-energy-RI},  we have
\alis{
	\text{bdy} 
	\lesssim {}& \frac{\de^{2(s-s_1)}}{v^{1-2\ld}} + \int_{u_1}^u  \frac{h^{-1}}{r^{1+2s_1} }  \(   w \al - \Ph \)^2 \Big|_{B_1}\di u^\prime.
}
Since on $B_1 \subset \R_I$, we have $\frac{1}{r} \lesssim \frac{1}{|u|}$, $\Om^2 h \sim 1$, and using the estimates in Lemma \ref{lem-R1-int-0}, we have $\al^2 + \Ph^2 \lesssim |u|^{2s}$ in $\R_I$, and therefore
\alis{
	\text{bdy} \lesssim v^{2\ld-1} \de^{2(s-s_1)} + \de^{2(s-s_1)}.
} 
Since $\mu, \al^2$ and $|\Ph|^2$ are all small enough by the bootstrap assumption \eqref{E:BT-R2-YM}, we then obtain the energy bound in $\R_{II}$
\ali{Energy-bd-R2-YM}{
	& \int_{C_u} \frac{ \Om^2 h }{r^{1+2s_1} } \( (\alp)^2 + \al^2 + \Ph^2 \) \di \ub \nnb \\
	& \qquad + \int_{\Cub}  \frac {\al^2 + \Ph^2 + h^2 (\p_u w)^2}{r^{1+2s_1}} h^{-1}  \di u \lesssim v^{2\ld-1}\de^{2(s-s_1)}. 
}
In particular, \eqref{E:Energy-bd-R2-YM} implies
\begin{align}
	 \int_{C_u} \frac{ \Om^2 h }{r } \( (\alp)^2 + \al^2 + \Ph^2 \) \di \ub \lesssim {}& v^{2\ld-1}\de^{2(s-s_1)} r^{2s_1}, \label{Energy-bd-R2-YM-Cu}\\
	 \int_{\Cub}  \frac {\al^2 + \Ph^2 + h^2 (\p_u w)^2}{r } h^{-1}  \di u \lesssim {}& v^{2\ld-1}\de^{2s}. \label{Energy-bd-R2-YM-Cb}
\end{align}

\subsubsection{Estimates for $\mu$}
Using the energy bounds \eqref{Energy-bd-R2-YM-Cu}-\eqref{Energy-bd-R2-YM-Cb}, we are able to estimate $\mu$. 
Integrating \eqref{eq-Lmu} in $\ub$ on each $C_u$ leads to
\ali{est-mu-R2-YM}{
&\mu + \int_{C_u} \Om^2 h \frac{\mu}{r} \di \ub \nnb\\
={}&  \mu|_{B_1} + \int_{C_u} \Om^2 h \(2 (1-\mu) \al^2 + \Ph^2 \)  \frac{1}{r} \di \ub \nnb \\
\lesssim {}& v^{2\ld-1}\de^{2(s-s_1)} r^{2s_1} \leq \ep^2. 
} Here we have used the fact \[ \mu|_{B_1} \lesssim |u|^{2s} \leq |u_1|^{2(s-s_1)} |u|^{2s_1} \lesssim \de^{2(s-s_1)} r^{2s_1}. \]

Furthermore, the bound for $\mu$ in turn helps to derive an estimate for $\Om^2 h$.
We first integrate \eqref{eq-Lbmu} in $u$, thus with the help of \eqref{Energy-bd-R2-YM-Cb} and \eqref{E:est-mu-R2-YM},
\ali{mu-Cb-YM}{
& \int_{\Cub} (1-\mu) \frac{\mu }{r} h^{-1} \di u \nnb \\
= {}& \mu (u, \ub) - \mu (u_1, \ub)+ \int_{\Cub} 2 h \frac{(\p_u w)^2}{r} + (1-\mu)   \frac{\Ph^2}{r} h^{-1} \di u \nnb \\
\lesssim {}& v^{2\ld-1}\de^{2s} = \ep^2. 
} Here $u_1 = \max \{u_0, - \ub/v\}$.

\subsubsection{Estimates for the geometry}
Eventually, taking \eqref{Energy-bd-R2-YM-Cu}-\eqref{Energy-bd-R2-YM-Cb} and \eqref{E:est-mu-R2-YM}-\eqref{E:mu-Cb-YM} into accounts, we can prove, in the same manner as Lemma \ref{lem-geo} that
\beq\label{est-geom-R2-YM}
\Big|\Om^2 h - \frac{1}{2} \Big| + \Big| \hb + \frac{1}{2} \Big| + |h-2| \lesssim \ep^2. 
\eeq

It remains to obtain the pointwise estimates for $\al$ and $\Ph$ from the energy bounds.

\subsubsection{Estimates for $\al$ and $\Ph$}
On each $C_u$, we integrate from $\ub=\ub_1 =\ub|_{C_u \cap B_1}$, then there are
\alis{
	\al^2\big|_{\ub_1}^{\ub} = {}& \int_{C_u} 2 r^{-1} \alp \al  \Om^2 h \di \ub, \\
	\Ph^2\big|_{\ub_1}^{\ub} 
	={}& \int_{C_u} 2 r^{-1} \Om^2 h \( 2 w \al - \Ph \)  \Ph \di \ub.
}
By virtue of the energy estimates \eqref{Energy-bd-R2-YM-Cu} in Region II, and the fact that in Region I, in particular on $B_1$, we have  \[ \al^2|_{B_1}, \Ph^2|_{B_1} \lesssim |u|^{2s} \leq \de^{2(s-s_1)} r^{2s_1}, \]
a Cauchy-Schwarz inequality leads to \[ \al^2 + \Ph^2 \lesssim v^{2\ld-1} \de^{2(s-s_1)} r^{2s_1} \leq \ep^2. \]
Together with the estimate for $\mu$ \eqref{E:est-mu-R2-YM}, we improve the second inequality in the bootstrap assumption \eqref{E:BT-R2-YM}.
We have proven the first part of Lemma \ref{lem-RII}.

\subsubsection{Estimate for $\alp$}
If, in addition, the data satisfy Assumption \ref{Ass-data2}, we can deduce a pointwise estimate for $\alp$. This implies that the solution remains in the same H\"{o}lder class.

Appealing to the energy bound \eqref{E:Energy-bd-R2-YM} and the pointwise estimates in the first part of Lemma \ref{lem-RII}, we integrate the second order transport equation \eqref{tran-alp2-YM}  to achieve an estimate for $\alp$.
\alis{
	& r^{-2s_1}(\alp)^2\big|_{u_1}^u  - \int_{\Cub} 2 \(1-s_1\) \hb h \frac{ h^{-1}}{r^{1+2s_1} } (\alp)^2 \di u \\
	={}& r^{-2s_1}  (\alp)^2\big|_{u_1}^u    +  \int_{\Cub} 2\(1-s_1\)  (1-\mu) h^{-1}   \frac{ (\alp)^2}{r^{1+2s_1} }  \di u \\
	\lesssim{}& \int_{\Cub} \( 1 + |r \al| + \mu + \al^2 + \Ph^2\)  h^{-1}  \frac{ \(|\al|  + |\Ph|\) |\alp|}{r^{1+2s_1}} \di u.
}
Then after applying a Cauchy-Schwarz inequality and absorbing constant on the right-hand side, we obtain
\alis{
	& r^{-2s_1}(\alp)^2 + \int_{\Cub}   \frac{ (\alp)^2}{r^{1+2s_1} } h^{-1} \di u  \\
	\lesssim {}& r^{-2s_1}(\alp)^2 (u_1, \ub) + \int_{\Cub} \( \frac {\al^2}{r^{1+2s_1}} + \frac {\Ph^2}{r^{1+2s_1}} \) h^{-1}  \di u \\
	\lesssim{}& \de^{2(s-s_1)} v^{2\ld-2} + v^{2\ld-1} \de^{2(s-s_1)} \lesssim \de^{2(s-s_1)} v^{2\ld-2}.
}Here $u_1 = \max \{u_0, - \ub/v\}$, and Data Assumption \ref{Ass-data2} is used.

\section{Proof of the main theorem \ref{extension thm-w}}\label{sec:5}

\bpf

As a consequence of Theorem \ref{thm-ext}, we have proved that on the last outgoing cone $C_0$, $\al \in C^0$ and the $H^1_{s_1}$ energy is bounded, \[\int_{C_0} \frac{(\alp)^2 + \al^2 + \Ph^2}{r^{1+2s_1}} \Om^2 h \di \ub \lesssim I_1. \] By the local well-posedness theorem in \cite[\S 4]{Li-Wang-extension1}, there is a solution $(r, \, m, \, \al) \in C^1 \times C^1 \times  H^1_{s_1} \cap C^0$ on the domain $\D (0; \ub^\ast)$, for some $\ub^\ast >0$.  

\epf

\appendix

\section{Local existence theorem}\label{sec-local}
In this section, we collect the local theorem for completeness.

The Yang--Mills equation can be alternatively written in terms of $\ha$  \eqref{def-ahat}
\beq\label{YM-1}
\p_u \p_{\ub} \ha +2  \frac{\Om^2}{r^2} \ha = - \Om^2 \frac{ \ha^2}{r^2} \(\ha+3\).
\eeq

\begin{theorem}\label{thm-local-w}
	Let $\ub_1 \in (u_0, \,+\infty)$ be any finite constant. Fix two constants $\ld$, $s$ such that 
	\[\frac{1}{4} \leq  \ld \leq \frac{1}{2}, \quad \text{and} \quad 0 < s\leq 0.005.\] 
	Suppose on the initial slice $C_{u_0}$, the energy is bounded \[  \int_{C_{u_0} } \frac{1}{r^{1+2s}} \( \frac{\ha^2}{r^2}  + \al^2 +  \xi^{1-2\ld}(\alp)^2 \) \di r <I_1. \]  There exists $u_\ast > u_0$ such that the SSEYM system admits a unique solution $\(r, \, m, \, \al \) \in C^1 \times C^1 \times H^1_{\xi, s} \cap C^0$ in the domain $\D:=\D(u_0, u_\ast; \ub_1)$, satisfying the bounds,
	\alis{
		& \int_{C_u} \frac{1}{r^{1+2s}} \( \frac{\ha^2}{r^2}  + \al^2 +  \xi^{1-2\ld}(\alp)^2 \)  \di  r  \lesssim I_1, \\
		& \int_{\Cub}  \frac{h^{-1}}{r^{1+2s}} \(  \frac{\ha^2}{r^2}   + h^2 (\p_u \ha)^2 \)  \di u \lesssim I_1,  \\
		&\iint_{\D}  \( \xi^{1-2\ld}\frac{(\alp)^2 }{r^{2+2s}} + \xi^{-2\ld} \frac{\al^2 }{r^{2+2s}} + \frac{\Ph^2 }{r^{2+2s}}  + \frac{h^2  (\p_u w)^2 }{r^{2+2s}} \) \Om^2 \di u \di \ub \lesssim I_1, \\
		& | r^{-1} \ha |^2 + |\p_u \ha|^2 + |\al|^2 + \mu \lesssim I_1 r^{2s},\\
		& | \ln\( 2 \Om^2h\) |, \, |\ln\(-2\hb\)|, \, |\ln \(h/2\)| \lesssim I_1.
	}
\end{theorem}

The proof of local existence in $\D_{\tInt}$ is analogous to \cite[\S 4]{Li-Wang-extension1}, except that we are now working in the weighted space. For local existence in $\D_{\tExt}$, we refer to the argument leading to Lemma \ref{lem-R1-int-0}. We omit the details.

\end{document}